\documentclass{article}

\newif\ifarxiv
\arxivtrue

\usepackage{graphicx}
\usepackage{amsmath,amssymb,amsthm,bm}
\usepackage[a4paper]{geometry}
\usepackage{algorithm,algorithmic}
\usepackage[colorlinks=false,pdfborder={0 0 0}]{hyperref}
\usepackage{authblk}
\usepackage{color}

\graphicspath{{fig/}}
\DeclareGraphicsExtensions{.mps,.pdf,.eps,.png}

\newenvironment{keywords}{\medskip\textbf{Keywords:}}{}
\newenvironment{AMS}{\medskip\textbf{AMS subject classifications (2020).}}{}

\newtheorem{theorem}{Theorem}

\newtheorem{lemma}{Lemma}

\newtheorem{corollary}{Corollary}
\theoremstyle{plain}

\DeclareMathOperator{\diag}{diag}

\newcommand*{\abs}[1]{\lvert#1\rvert}

\newcommand*{\norm}[1]{\Vert#1\rVert}

\def\adots{\mathinner{\mkern2mu\raise1pt\hbox{.}\mkern2mu
    \raise4pt\hbox{.}\mkern2mu\raise7pt\hbox{.}\mkern1mu}}

\newcommand*{\macheps}{\bm u}
\newcommand*{\machepslow}{\bm{u}_{\mathrm{\ell}}}
\newcommand*{\machepsmedm}{\bm{u}_{\mathrm{m}}}

\DeclareMathOperator{\fllow}{f{}l_{low}}

\newcommand{\Acal}{\mathcal{A}}
\newcommand{\Acalhat}{\widehat{\mathcal{A}}}

\newcommand{\HH}{\mathcal{H}}
\newcommand{\GG}{\mathcal{G}}

\newcommand{\LL}{\mathcal{L}}
\newcommand{\LLhat}{\widehat{\mathcal{L}}}

\newcommand{\UU}{\mathcal{U}}
\newcommand{\UUhat}{\widehat{\mathcal{U}}}

\newcommand{\Scal}{\mathcal{S}}

\newcommand{\Z}{\mathbb{Z}}
\newcommand{\F}{\mathbb{F}}

\newcommand{\esc}{\operatorname{esc}}

\title{Adaptive accuracy-driven parameter selection for the Ozaki-II scheme and its application to block LU factorization}
\author[1]{Erin Carson}
\author[1]{Yuxin Ma}
\affil[1]{Department of Numerical Mathematics, Faculty of Mathematics and Physics, Charles University, Sokolovsk\'{a} 49/83, 186 75 Praha 8, Czechia}

\begin{document}
\maketitle

\begin{abstract}
The Ozaki-II scheme emulates high-precision matrix multiplication using a sequence of integer matrix multiplications based on the Chinese remainder theorem.
We develop an accuracy-driven parameter selection strategy that minimizes the number of integer matrix multiplications subject to accuracy and reconstruction constraints, allowing different fixed-point bit counts for the two input matrices.
We then exploit the rounding error analysis of block LU factorization to adapt the accuracy of successive trailing updates using information from previously computed factors.
We establish normwise and componentwise backward stability for the resulting algorithms, respectively.
Numerical experiments demonstrate that the adaptive strategies achieve the desired backward accuracy and can substantially reduce the number of integer matrix multiplications required in later trailing updates.
\medskip

\begin{keywords}
matrix multiplication, block LU, Ozaki-II scheme, integer arithmetic, mixed precision, error analysis
\end{keywords}

\begin{AMS}
65F05, 65G50, 65Y10
\end{AMS}
\end{abstract}

\section{Introduction}
\label{sec:introduction}
Low-precision floating-point and integer general matrix multiplication (GEMM) can be performed at substantially higher throughput than conventional double-precision matrix multiplication on modern accelerator architectures.
For example, on the NVIDIA B200 GPU, the theoretical peak performance for dense matrix multiplication is approximately 37~TFLOP/s in double precision (FP64), compared with 4.5~ PFLOP/s in FP8 and 4.5 POP/s in INT8 arithmetic~\cite{NVIDIABlackwell}.
Thus, the peak arithmetic throughput of FP8 and INT8 Tensor Cores is more than two orders of magnitude higher than that of conventional FP64 arithmetic.
This substantial performance gap has motivated the development of mixed-precision algorithms that emulate high-precision matrix multiplication using a sequence of low-precision or integer matrix multiplications, prominent examples being the Ozaki-I and Ozaki-II schemes.

The Ozaki-I scheme, originally proposed by~\cite{Ozaki2012,Ozaki2013}, is based on error-free transformations for matrix multiplication.
The basic idea is to decompose each input matrix into a sum of several matrices with restricted significand lengths, compute the products of selected pairs of these matrices exactly using lower-precision arithmetic, and accumulate the resulting products in higher precision.
Originally developed for floating-point arithmetic, the scheme has subsequently been adapted to exploit FP16 Tensor Cores~\cite{Ozaki2020} and INT8 Tensor Cores~\cite{OOY2024,UOI2025}.
More recently,~\cite{OUI2026} proposed the Ozaki-II scheme, which is based on the Chinese remainder theorem (CRT).
Instead of decomposing the input matrices into multiple slices, Ozaki-II first converts appropriately scaled input matrices into integer matrices, represents them by their residues with respect to a set of pairwise coprime moduli, and computes one integer GEMM for each modulus.
The integer matrix product is then reconstructed using the CRT and rescaled to obtain an approximation to the original floating-point matrix product.
Although both schemes can exploit high-throughput integer matrix multiplication units, a major advantage of Ozaki-II is that it can substantially reduce the number of required integer GEMMs.
For fixed low-precision arithmetic and inner dimension, the number of GEMMs required by Ozaki-I generally grows quadratically with the target significand length, whereas that required by Ozaki-II grows approximately linearly.
This makes Ozaki-II particularly attractive for emulating high-precision matrix multiplication on modern accelerator architectures.

Several recent studies have investigated the numerical accuracy of the Ozaki-II scheme and the selection of its parameters.
In~\cite{UOI2026-error}, the authors develop a deterministic error analysis of Ozaki-II, which explains how the numerical accuracy depends on the number of moduli and the dynamic range of the input matrices.
An improved scaling strategy is proposed in~\cite{Kawakami2026} that guarantees the uniqueness of CRT reconstruction without requiring an additional matrix multiplication.
More recently, in~\cite{BCG2026}, the authors derive accuracy-driven criteria for selecting the fixed-point bit count based on the exponent span capacity and discuss the selection of the number of moduli in Ozaki-II.
Beyond the accuracy of individual matrix products, recent work has also investigated how to exploit the error analysis of higher-level numerical algorithms to adapt the accuracy of the underlying Ozaki matrix multiplications.
In~\cite{CM2026}, we developed normwise and componentwise criteria for selecting the number of splits in the floating-point Ozaki-I scheme and further proposed adaptive strategies for the trailing updates in block LU factorization.
A similar idea is used in~\cite{KDG2026} to develop an adaptive precision Cholesky factorization based on a backward error analysis of the fixed-point Ozaki-I scheme and to extend their approach to the adaptive selection of the number of moduli in Ozaki-II using a first-order error analysis.

In this work, we investigate how the Ozaki-II scheme can be integrated into block LU factorization based on a rounding error analysis of the factorization.
This work is motivated in part by the High-Performance Linpack (HPL) benchmark, for which NVIDIA's recent implementation supports FP64 emulation using the Ozaki schemes on Blackwell GPUs~\cite{nvidiaHPL}.
Unlike the parameter selection strategies in~\cite{BCG2026,KDG2026}, we explicitly formulate a joint optimization problem that minimizes the number of moduli \(N\) subject to both accuracy and CRT constraints, allowing different fixed-point bit counts for the two input matrices.
Building on this optimization problem and following the approach of~\cite{CM2026} for Ozaki-I, we develop adaptive Ozaki-II strategies for computing the matrix products involved in the trailing updates of block LU, targeting normwise and componentwise backward stability, respectively.
The key idea is to exploit the information available from previously computed LU factors to adapt the accuracy requirements of successive trailing updates, rather than imposing the same accuracy requirement on each individual matrix product.
This allows us to adaptively reduce the number of moduli \(N\), and hence the number of integer GEMMs required by Ozaki-II, while maintaining the backward stability of the overall factorization.

The remainder of the paper is organized as follows.
We begin with an overview of the Ozaki-II scheme in Section~\ref{sec:preliminary}.
In Section~\ref{sec:oz2-accuracy-driven}, we formulate and solve a joint optimization problem with accuracy and CRT constraints to select parameters for Ozaki-II matrix multiplication based on accuracy requirements.
In Section~\ref{sec:oz2-block-lu}, we use rounding error analysis for block LU factorization to design adaptive Ozaki-II strategies for trailing updates and establish their normwise and componentwise backward stability, respectively.
In Section~\ref{sec:experiments}, we present numerical experiments that assess the backward accuracy of the proposed strategies and the number of GEMMs they require.

Throughout the paper, we adopt MATLAB-style notation for submatrices.
For instance, $A_{i:j,k:l}$ is the submatrix of $A$ obtained by selecting rows $i,\ldots,j$ and columns $k,\ldots,l$.
We write the LU factors as $\LL$ and $\UU$ when treating them as block matrices or referring to their block submatrices, and as $L$ and $U$ when working with individual entries, rows, or columns.
Both pairs denote the same factors; the choice of notation simply indicates whether the argument proceeds at the block or scalar level.
The notations \(\norm{\cdot}_1\), \(\norm{\cdot}_2\), and \(\norm{\cdot}_\infty\) denote the \(1\)-norm, \(2\)-norm, and infinity norm, respectively.
Given a matrix \(A=(A_{ij})\), we write \(\abs{A}\) for the matrix obtained by taking the absolute value of each entry, so that \(\abs{A}=(\abs{A_{ij}})\).

\section{Ozaki-II matrix multiplication}
\label{sec:preliminary}

\subsection{The Ozaki-II framework}
\label{subsec:ozaki2-framework}

Let \(A\in\F_{64}^{m\times k}\) and \(B\in\F_{64}^{k\times n}\), and consider the matrix product \(C=AB\).%
\footnote{Although most existing implementations target FP64 GEMM, the Ozaki-II framework also applies to other input and output precisions.}
Unlike Ozaki-I, which evaluates a truncated collection of products of low-precision slices, Ozaki-II proposed by~\cite{OUI2026} quantizes the inputs into integer matrices and recovers their exact integer product through integer GEMMs and the Chinese remainder theorem (CRT).
The integer entries may require substantially more than eight bits, even though each integer GEMM uses small integer operands.
Ozaki-II consists of two main stages: fixed-point quantization of the inputs, followed by modular integer GEMMs and CRT reconstruction.
We describe these two stages in the following subsubsections.

\subsubsection{Fixed-point quantization}
Let \(D_A=\diag(\mu_1,\ldots,\mu_m)\) and \(D_B=\diag(\nu_1,\ldots,\nu_n)\), where the positive power-of-two scaling factors \(\mu_r\) and \(\nu_t\) may differ across rows and columns, respectively.
The inputs are converted into integer matrices by
\begin{equation}
 Q_{rl}=\mathcal Q(\mu_r A_{rl}),\qquad
 W_{l t}=\mathcal Q(\nu_t B_{l t}),
 \qquad Q\in\Z^{m\times k},\quad W\in\Z^{k\times n},
 \label{eq:oz2-quantized-inputs}
\end{equation}
where \(\mathcal Q\) denotes an integer quantizer.
The original algorithm uses truncation toward zero, whereas the accuracy-driven fixed-point model in~\cite{BCG2026} uses round-to-nearest.
The scaled integer representations correspond to the perturbed inputs
\begin{equation}
 \widetilde A=D_A^{-1}Q=A+\Delta A,\qquad
 \widetilde B=WD_B^{-1}=B+\Delta B.
 \label{eq:oz2-quantized-matrices}
\end{equation}
The scaling factors determine the quantization accuracy and the integer range needed for CRT reconstruction.
Existing strategies for choosing them are discussed in Section~\ref{subsec:ozaki2-scaling-strategies}.

\subsubsection{Integer GEMMs and CRT reconstruction}
Choose pairwise coprime moduli \(p_1,\ldots,p_N\) and let \(P_N=\prod_{j=1}^N p_j\).
For each modulus \(p_j\), reduce the integer inputs and perform one integer GEMM:
\begin{equation}
 Q^{(j)}\equiv Q\pmod{p_j},\qquad
 W^{(j)}\equiv W\pmod{p_j},\qquad
 H^{(j)}=Q^{(j)}W^{(j)}.
 \label{eq:oz2-modular-products}
\end{equation}
Since \(H^{(j)}\equiv QW\pmod{p_j}\), the \(N\) computed integer products provide the congruences needed for CRT reconstruction.
In particular, \(H^{(j)}\) need not itself be reduced modulo \(p_j\), because CRT depends only on its residue class.

Choose \(c_j\) such that \((P_N/p_j)c_j\equiv1\pmod{p_j}\).
The integer product \(H=QW\) is reconstructed by
\begin{equation}
H=\left(\sum_{j=1}^N H^{(j)}\frac{P_N}{p_j}c_j\right)\bmod P_N.
\label{eq:oz2-crt-reconstruction}
\end{equation}
The operation \(\bmod P_N\) is applied entrywise using the symmetric remainder in \([-P_N/2,P_N/2)\).
The reconstruction is exact provided that
\begin{equation}
2\max_{r,t}\abs{(QW)_{rt}}<P_N.
\label{eq:oz2-crt-condition}
\end{equation}
A certified bound on the magnitude of the integer product can enforce this condition without computing \(QW\) in advance.
For INT8 GEMMs, the moduli can be selected in \([2,256]\), with centered representatives in the signed INT8 range and sufficiently short or partitioned inner products to avoid INT32 overflow~\cite{OUI2026}.
Thus, \(N\) integer GEMMs are sufficient, followed by CRT reconstruction and inverse scaling.
Finally, the original scale is recovered through
\begin{equation}
 \widetilde C=D_A^{-1}HD_B^{-1}=\widetilde A\widetilde B,
 \label{eq:oz2-fixed-product}
\end{equation}
The exact rescaled product \(\widetilde C\) approximates \(AB\) through the quantization of the inputs.
The final computed output is \(\widehat C=\operatorname{fl}_{\mathrm{out}}(\widetilde C)\), where \(\operatorname{fl}_{\mathrm{out}}\) denotes rounding to the output floating-point format.

\subsubsection{Scaling and parameter selection strategies}
\label{subsec:ozaki2-scaling-strategies}
Existing Ozaki-II methods primarily follow two strategies: a CRT-capacity-driven strategy that first specifies the available moduli and an accuracy-driven strategy that first specifies the quantization precision.
Both allow row-dependent and column-dependent scaling, but the order in which the accuracy and integer-range requirements are imposed differs.

\paragraph{CRT-capacity-driven strategy.}
In the CRT-capacity-driven strategy, the number of moduli \(N\), and hence their product \(P_N\), is prescribed first.
The integer bit widths and row/column scaling factors are then chosen to exploit the available CRT range while ensuring exact CRT reconstruction.
The original Ozaki-II~\cite{OUI2026} follows this strategy.
If \(\abs{Q_{rl}}\le2^{k_A}\) and \(\abs{W_{l t}}\le2^{k_B}\), the sufficient CRT condition \(2k2^{k_A+k_B}<P_N\) motivates the following choice of integer bit widths
\begin{equation}
 k_A+k_B=\left\lfloor\log_2\frac{P_N/2-1}{k}\right\rfloor,
 \quad\text{and then}\quad
 k_A=k_B=\left\lfloor\frac12\log_2\frac{P_N/2-1}{k}\right\rfloor
 \label{eq:oz2-original-bits}
\end{equation}
for equal input precisions.
The second formula is a symmetric choice rather than an assertion that its two values always sum to the first formula.
Increasing \(N\) enlarges the integer range and permits finer input quantization, but the chosen bit widths need not preserve all FP64 digits when a row or column has a wide exponent distribution.

With \(N\) fixed, two variants of the original Ozaki-II algorithm are
considered in~\cite{OUI2026}: \emph{OS II-fast} and \emph{OS II-accu}.
The former uses the Cauchy--Schwarz inequality to bound \(\abs{A}\abs{B}\) and determine the scaling factors, requiring \(O((m+n)k)\) preprocessing operations.
The latter uses an auxiliary INT8 GEMM to obtain a tighter bound on \(\abs{A}\abs{B}\), allowing less conservative scaling at an additional \(O(mnk)\) cost.
An improved fast mode proposed in~\cite{Kawakami2026} chooses the largest powers of two satisfying, for nonzero rows and columns,
\begin{equation}
 \mu_r\le\frac{\sqrt{(P_N-1)/2}}{\norm{A_{r,:}}_2},\qquad
 \nu_t\le\frac{\sqrt{(P_N-1)/2}}{\norm{B_{:,t}}_2}.
 \label{eq:oz2-improved-fast}
\end{equation}
For truncation toward zero, these inequalities imply \(2(\abs{Q}\abs{W})_{rt}\le P_N-1<P_N\), so they certify CRT recovery without an auxiliary GEMM.
A subsequent deterministic error analysis in~\cite{UOI2026-error} provides a bound on the quantization error in terms of the modulus product and the chosen scaling factors. 
This bound can also be used to estimate the number of moduli \(N\) required to meet a prescribed error tolerance.

\paragraph{Accuracy-driven strategy.}
In the accuracy-driven strategy, a prescribed floating-point accuracy target determines the fixed-point mantissa bit count \(\widehat M\), measured relative to the maximum magnitude in each row of \(A\) and each column of \(B\).
For nonzero rows and columns, let
\begin{equation}
 a_r=\norm{A_{r,:}}_\infty,\quad
 b_t=\norm{B_{:,t}}_\infty,\quad
 h_r=2^{\lfloor\log_2 a_r\rfloor},\quad
 g_t=2^{\lfloor\log_2 b_t\rfloor}.
 \label{eq:oz2-row-column-scales}
\end{equation}
For a prescribed \(\widehat M\), the fixed scaling in~\cite{BCG2026} uses round-to-nearest in~\eqref{eq:oz2-quantized-inputs} and chooses
\begin{equation}
 \mu_r=2^{\widehat M-1}/h_r,\qquad
 \nu_t=2^{\widehat M-1}/g_t,
 \label{eq:oz2-fixed-scaling}
\end{equation}
with zero rows and columns treated separately.
This gives the quantization error bounds
\begin{equation}
 \abs{\Delta A_{rl}}\le 2^{-\widehat M}h_r,\qquad
 \abs{\Delta B_{l t}}\le 2^{-\widehat M}g_t.
 \label{eq:oz2-quantization-bit-error}
\end{equation}
Because each row or column shares one fixed-point spacing, \(\widehat M=53\) does not necessarily preserve all significant bits of its FP64 entries.
The exponent span capacity (ESC), introduced in~\cite{SchwarzEtAl2026} and further analyzed in~\cite{FasiMaryMikaitis2026}, quantifies the extra fixed-point precision needed for a prescribed floating-point accuracy.
A refined \(1\)-norm ESC is used in~\cite{BCG2026}: for row--column pairs with \((\abs{A}\abs{B})_{rt}>0\), define
\begin{equation}
 \esc_1(A_{r,:},B_{:,t})
 =\log_2\frac{a_rb_t}{(\abs{A}\abs{B})_{rt}},\qquad
 \esc_1(A,B)=\max_{(r,t)\in\{(r,t):\,(\abs{A}\abs{B})_{rt}>0\}}
 \esc_1(A_{r,:},B_{:,t}).
 \label{eq:oz2-esc-bits}
\end{equation}
Pairs with a zero absolute inner product are treated separately, since zero-preserving quantization also gives a zero product for such pairs.
To match the classical FP64 worst-case dot-product error bound to first order, a sufficient bit-count rule is
\begin{equation}
 \widehat M\ge 53+\max\{1,\esc_1(A,B)\}.
 \label{eq:oz2-esc-bit-choice}
\end{equation}
The implementation in~\cite{BCG2026} estimates ESC using an auxiliary BF16 GEMM with FP32 accumulation and includes safeguards and guard bits for the accuracy guarantee.
Once \(\widehat M\) is fixed, the quantized integers satisfy \(\abs{Q_{rl}},\abs{W_{l t}}\le 2^{\widehat M}\), giving the worst-case bound and sufficient CRT condition
\begin{equation}
 \abs{H_{rt}}\le k2^{2\widehat M},\qquad
 P_N>2k2^{2\widehat M}.
 \label{eq:oz2-worst-case-crt}
\end{equation}
This condition may be overly conservative because it assumes that all \(k\) integer products can have their maximum magnitude simultaneously.
To obtain a data-dependent estimate, \cite[Algorithm~7]{BCG2026} uses the same auxiliary BF16 GEMM on suitably normalized, nonnegative input magnitudes to estimate their absolute inner products.
Let \(\widetilde Z_{rt}\) denote the resulting estimate for output entry \((r,t)\), and let \(e_{\mathrm{top}}\) be the exponent used to scale the BF16 inputs.
The normalized quantity \(2^{-2e_{\mathrm{top}}}\widetilde Z_{rt}\) estimates the magnitude of the absolute integer dot product relative to \(2^{2\widehat M}\).
For positive estimates, the algorithm computes an additional accumulation bit count and the total integer-product bit count as
\begin{equation}
 \begin{aligned}
 \texttt{extra\_c\_bits}
 &=\max_{r,t}\max\!\left\{\left\lceil\log_2\widetilde Z_{rt}\right\rceil
        -2e_{\mathrm{top}}+1,\,0\right\},\\
 \texttt{c\_bits}&=2\widehat M+\texttt{extra\_c\_bits}.
 \end{aligned}
 \label{eq:oz2-c-bits}
\end{equation}
With the conservative rounding and exceptional-case handling of~\cite{BCG2026}, this bit count bounds the required signed integer-product range.
The moduli are then chosen so that \(\log_2P_N>\texttt{c\_bits}\), ensuring~\eqref{eq:oz2-crt-condition} without resorting to the worst-case factor \(k\).
Thus, the auxiliary BF16 GEMM can reduce \(N\) by exploiting the actual magnitudes and overlap of the inputs, but introduces an additional low-precision GEMM for parameter selection.
For fixed quantized inputs, increasing \(N\) enlarges the exact-reconstruction range but does not reduce their quantization error.

\subsection{Computational cost and error}
\label{subsec:ozaki2-cost-error}
We now consider the computational cost and error sources for Ozaki-II.

\subsubsection{Computational cost}
\label{subsubsec:cost}
The principal operations and their arithmetic costs are as follows.
\begin{enumerate}
 \item \emph{Scaling and integer quantization.}
 For fixed or fast scaling rules, row and column scaling parameters and quantized inputs are obtained by scanning \(A\) and \(B\), requiring \(O((m+n)k)\) operations.
 \item \emph{Conversion to modular inputs.}
 Forming the residues of \(Q\) and \(W\) for all \(N\) moduli takes \(O(N(m+n)k)\) scalar integer operations.
 \item \emph{Integer GEMMs.}
Performing the \(N\) integer matrix multiplications takes \(O(Nmnk)\) arithmetic operations and typically dominates the computational cost, especially for large cases.
\item \emph{Entrywise CRT reconstruction and inverse scaling.}
For each of the \(mn\) output entries, CRT reconstructs the signed integer product from the matching entries in the \(N\) integer GEMM results.
Reconstruction takes \(O(Nmn)\) operations and may involve costly multiword integer arithmetic.
Further \(O(mn)\) operations undo the scaling and convert the output.
Since CRT processes entries individually rather than using highly accelerated GEMM kernels, its runtime cost can be substantial, especially when \(k\) is small.
\end{enumerate}
The discussion of cost makes clear that keeping \(N\) small is important for performance.

\subsubsection{Error sources}
The total error in the computed output \(\widehat C\) consists of the quantization error in \(\widetilde C\) and the rounding error when the exact integer product is rescaled and converted to the output floating-point format:
\begin{equation}
 \widehat C-AB
 =(\widetilde C-AB)+(\widehat C-\widetilde C).
 \label{eq:oz2-total-error-decomposition}
\end{equation}
For round-to-nearest integer quantization, the input perturbations satisfy \(\abs{\Delta A_{rl}}\le(2\mu_r)^{-1}\) and \(\abs{\Delta B_{l t}}\le(2\nu_t)^{-1}\).
Assuming exact integer multiplication and CRT reconstruction, the first term in~\eqref{eq:oz2-total-error-decomposition} is bounded by
\begin{equation}
 \begin{aligned}
 \widetilde C-AB
 &=\Delta A\,B+A\,\Delta B+\Delta A\,\Delta B,\\
 \abs{(\widetilde C-AB)_{rt}}
 &\le \frac{\norm{B_{:,t}}_1}{2\mu_r}
       +\frac{\norm{A_{r,:}}_1}{2\nu_t}
       +\frac{k}{4\mu_r\nu_t}.
 \end{aligned}
 \label{eq:oz2-quantization-error}
\end{equation}
For truncation toward zero, the coefficients \(1/2,1/2,1/4\) in this bound are replaced by \(1,1,1\).
For the second term, assume that inverse power-of-two scaling and output conversion yield a correctly rounded value of \(\widetilde C\), without overflow or underflow.
Then, with \(\macheps_{\mathrm{out}}\) denoting the unit roundoff of the output format,
\begin{equation}
 \abs{(\widehat C-\widetilde C)_{rt}}
 \le \macheps_{\mathrm{out}}\abs{\widetilde C_{rt}}.
 \label{eq:oz2-rescaling-rounding-error}
\end{equation}
Combining the two contributions gives
\begin{equation}
 \begin{aligned}
 \abs{(\widehat C-AB)_{rt}}
 &\le \abs{(\widetilde C-AB)_{rt}}
       +\abs{(\widehat C-\widetilde C)_{rt}}\\
 &\le (1+\macheps_{\mathrm{out}})\Bigl(\frac{\norm{B_{:,t}}_1}{2\mu_r}
       +\frac{\norm{A_{r,:}}_1}{2\nu_t}
       +\frac{k}{4\mu_r\nu_t}\Bigr)
       +\macheps_{\mathrm{out}}\abs{(AB)_{rt}}.
 \end{aligned}
 \label{eq:oz2-total-error-bound}
\end{equation}
If CRT reconstruction or inverse scaling uses inexact intermediate arithmetic rather than a correctly rounded output conversion, additional implementation-dependent rounding errors must be included~\cite{UOI2026-error}.

\section{Accuracy-driven parameter selection for Ozaki-II matrix multiplication}
\label{sec:oz2-accuracy-driven}

The cost of Ozaki-II is primarily determined by the number of modular integer GEMMs, whereas the fixed-point bit counts determine both the quantization error and the integer range to be reconstructed.
Following the accuracy-driven viewpoint of~\cite{BCG2026}, we prescribe the final accuracy and then seek the least expensive admissible choice of quantization precision and CRT moduli.
Unlike the single-bit-count rule in~\eqref{eq:oz2-fixed-scaling}, we allow different bit counts for the two inputs, which can further reduce the required CRT capacity.

Let \(A\in\F_{64}^{m\times k}\) and \(B\in\F_{64}^{k\times n}\) be as in Section~\ref{sec:preliminary}, and let \(\macheps\) denote the output unit roundoff.
For two positive integer bit counts \(\widehat M_A\) and \(\widehat M_B\), we use the row and column scales \(h_r,g_t\) from~\eqref{eq:oz2-row-column-scales} and set
\begin{equation}
 \mu_r=\frac{2^{\widehat M_A-1}}{h_r},\qquad
 \nu_t=\frac{2^{\widehat M_B-1}}{g_t}.
 \label{eq:oz2-gemm-two-scales}
\end{equation}
Zero rows and columns are represented exactly and excluded from divisions by their scales.
We assume round-to-nearest integer quantization, exact modular integer products and CRT reconstruction, and one correctly rounded conversion of the exact rescaled product to the output format, with no overflow or problematic underflow.

\subsection{Accuracy and CRT constraints}
\label{subsec:oz2-gemm-constraints}
We first discuss the accuracy and CRT constraints for choosing parameters.

\subsubsection{Accuracy constraint}
\label{subsubsec:accuracy-constraint}
By the quantization error bound shown in~\eqref{eq:oz2-quantization-error}, we define
\begin{equation}
 \mathcal E_{rt}(M_A,M_B)
 :=2^{-M_A}h_r\norm{B_{:,t}}_1+2^{-M_B}g_t\norm{A_{r,:}}_1+k2^{-(M_A+M_B)}h_rg_t,
 \label{eq:oz2-gemm-error-certificate}
\end{equation}
satisfying \(\abs{(\widetilde C-AB)_{rt}}\le\mathcal E_{rt}(\widehat M_A,\widehat M_B)\).
From the two error sources in~\eqref{eq:oz2-total-error-decomposition},
\begin{equation}
 \abs{(\widehat C-AB)_{rt}}
 \le(1+\macheps)\mathcal E_{rt}(M_A,M_B)+\macheps\abs{(AB)_{rt}}.
 \label{eq:oz2-gemm-total-certificate}
\end{equation}
Thus, for a given tolerance \(\varepsilon>\macheps\) and a nonnegative reference matrix \(S\) satisfying \(\abs{AB}\le S\), the sufficient condition
\begin{equation}
 \mathcal E_{rt}(M_A,M_B)\le\varepsilon_q S_{rt},\qquad
 \varepsilon_q:=\frac{\varepsilon-\macheps}{1+\macheps},
 \label{eq:oz2-gemm-error-budget}
\end{equation}
ensures \(\abs{\widehat C-AB}\le\varepsilon S\).
The subtraction of \(\macheps\) from \(\varepsilon\) reserves the rounding-error contribution of the final output conversion, rather than incorrectly assigning the entire error budget to quantization.
For a nonnegative reference matrix \(S\), let \(\mathcal I_S\) consist of pairs \((r,t)\) with \(S_{rt}>0\), a nonzero row \(A_{r,:}\), and a nonzero column \(B_{:,t}\).
If \(\mathcal I_S\) is nonempty, define
\begin{equation}
 \alpha^{(S)}:=\max_{(r,t)\in\mathcal I_S}\frac{h_r\norm{B_{:,t}}_1}{S_{rt}},\qquad
 \beta^{(S)}:=\max_{(r,t)\in\mathcal I_S}\frac{g_t\norm{A_{r,:}}_1}{S_{rt}},\qquad
 \gamma^{(S)}:=\max_{(r,t)\in\mathcal I_S}\frac{k h_rg_t}{S_{rt}}.
 \label{eq:oz2-gemm-general-coefficients}
\end{equation}
Consequently, all the accuracy inequalities in~\eqref{eq:oz2-gemm-error-budget} with \((r,t)\in\mathcal I_S\) are satisfied if
\begin{equation}
 \mathcal E^{(S)}(M_A,M_B)
 :=\alpha^{(S)}2^{-M_A}+\beta^{(S)}2^{-M_B}+\gamma^{(S)}2^{-(M_A+M_B)}\le\varepsilon_q.
 \label{eq:oz2-gemm-general-scalar}
\end{equation}
Taking the three maxima separately reduces the accuracy requirements in~\eqref{eq:oz2-gemm-error-budget} to a single, inexpensive sufficient constraint, at the expense of possible conservatism.
The original componentwise constraints~\eqref{eq:oz2-gemm-error-budget} can also be used directly, but checking them for each candidate bit count is more expensive; both approaches are discussed in Section~\ref{subsec:oz2-gemm-simplification}.
Entries with \(S_{rt}=0\) require an exact-zero guarantee, which holds for both choices in the following.
We consider the following two accuracy criteria and their associated coefficients in~\eqref{eq:oz2-gemm-general-coefficients}:
\begin{enumerate}
 \item \emph{Normwise accuracy.
 Choose \(S_{rt}=\norm{A_{r,:}}_2\norm{B_{:,t}}_2\), for which \(\abs{(AB)_{rt}}\le S_{rt}\) follows from the Cauchy--Schwarz inequality.}
 Then the coefficients defined in~\eqref{eq:oz2-gemm-general-coefficients} are
 \begin{equation}
  \begin{split}
   \alpha^{(S)}
   &=\left(\max_{r\in\{r:A_{r,:}\ne0\}}\frac{h_r}{\norm{A_{r,:}}_2}\right)
     \left(\max_{t\in\{t:B_{:,t}\ne0\}}\frac{\norm{B_{:,t}}_1}{\norm{B_{:,t}}_2}\right),\\
   \beta^{(S)}
   &=\left(\max_{r\in\{r:A_{r,:}\ne0\}}\frac{\norm{A_{r,:}}_1}{\norm{A_{r,:}}_2}\right)
     \left(\max_{t\in\{t:B_{:,t}\ne0\}}\frac{g_t}{\norm{B_{:,t}}_2}\right),\\
   \gamma^{(S)}
   &=k\left(\max_{r\in\{r:A_{r,:}\ne0\}}\frac{h_r}{\norm{A_{r,:}}_2}\right)
     \left(\max_{t\in\{t:B_{:,t}\ne0\}}\frac{g_t}{\norm{B_{:,t}}_2}\right).
  \end{split}
  \label{eq:oz2-gemm-normwise-ratios}
 \end{equation}
 Here, \(h_r\) and \(g_t\) are defined in~\eqref{eq:oz2-row-column-scales}, and these coefficients can be computed in \(O((m+n)k)\) operations.
 \item \emph{Componentwise accuracy.}
 Choose \(S=\abs{A}\abs{B}\), that is, \(S_{rt}=\sum_{\ell=1}^{k}\abs{A_{r\ell}B_{\ell t}}\), for which \(\abs{AB}\le S\) holds componentwise.
 For this choice, the coefficients defined in~\eqref{eq:oz2-gemm-general-coefficients} are
 \begin{equation}
   \alpha^{(S)}=\max_{(r,t)\in\mathcal I_S}\frac{h_r\norm{B_{:,t}}_1}{S_{rt}},\qquad
   \beta^{(S)}=\max_{(r,t)\in\mathcal I_S}\frac{g_t\norm{A_{r,:}}_1}{S_{rt}},\qquad
   \gamma^{(S)}=\max_{(r,t)\in\mathcal I_S}\frac{kh_rg_t}{S_{rt}}.
  \label{eq:oz2-gemm-componentwise-coefficients}
 \end{equation}
 If \(S_{rt}=0\), the corresponding integer product entry is exactly zero because round-to-nearest integer quantization preserves zeros.
 Directly forming \(S\) costs \(O(mnk)\) operations, but its coefficient estimates can be obtained from one low-precision nonnegative GEMM with certified lower bounds, as described in the following, without forming the exact product.
 To avoid the auxiliary low-precision GEMM needed to form \(S=\abs{A}\abs{B}\), we instead use the simplest of the three inexpensive lower bounds proposed in~\cite[Section~3.3]{CM2026}, which costs \(O((m+n)k)\) operations.
 For nonzero rows and columns, define
 \begin{equation}
  \begin{split}
   \xi_{\mathrm{col}}
   &=\sum_{\ell=1}^{k}
    \left(\min_{r\in\{r:A_{r,:}\ne0\}}\frac{\abs{A_{r\ell}}}{a_r}\right)
    \left(\min_{t\in\{t:B_{:,t}\ne0\}}\frac{\abs{B_{\ell t}}}{b_t}\right),\\
   \xi_{\mathrm{sum}}
   &=\max\!\left\{0,\,\min_{r\in\{r:A_{r,:}\ne0\}}\sum_{\ell=1}^{k}\frac{\abs{A_{r\ell}}}{a_r}
    +\min_{t\in\{t:B_{:,t}\ne0\}}\sum_{\ell=1}^{k}\frac{\abs{B_{\ell t}}}{b_t}-k\right\},\\
   \xi& =\max\{\xi_{\mathrm{col}},\xi_{\mathrm{sum}}\},
  \end{split}
  \label{eq:oz2-gemm-overlap-lower-bound}
 \end{equation}
 where \(a_r\) and \(b_t\) are defined in~\eqref{eq:oz2-row-column-scales}.
 As shown in~\cite{CM2026}, this yields \(S_{rt}\ge\xi a_rb_t\ge\xi h_rg_t\) for all nonzero row--column pairs.
 Consequently, when \(\xi>0\), the coefficients in~\eqref{eq:oz2-gemm-componentwise-coefficients} satisfy the inexpensive upper bounds
 \begin{equation}
 \alpha^{(S)}\le\frac{1}{\xi}\max_{t\in\{t:B_{:,t}\ne0\}}\frac{\norm{B_{:,t}}_1}{g_t},\qquad \beta^{(S)}\le\frac{1}{\xi}\max_{r\in\{r:A_{r,:}\ne0\}}\frac{\norm{A_{r,:}}_1}{h_r},\qquad \gamma^{(S)}\le\frac{k}{\xi}.
 \label{eq:oz2-gemm-componentwise-cheap}
\end{equation}
 Using these upper bounds in~\eqref{eq:oz2-gemm-general-scalar} gives a sufficient componentwise accuracy condition without computing \(\abs{A}\abs{B}\).
 If \(\xi=0\), this bound is inconclusive, and a sharper lower bound for \(S\) or a lower precision GEMM fallback is needed.
\end{enumerate}

\subsubsection{CRT constraint}
To enforce~\eqref{eq:oz2-crt-condition}, we consider three strategies for bounding the integer product without computing it exactly.
Each strategy supplies a bound \(\mathcal T\) satisfying \(\max_{r,t}\abs{(QW)_{rt}}\le\mathcal T\), but they differ in whether an auxiliary low-precision GEMM is used and which product it approximates.

\paragraph{Row/column-norm strategy.}
For nonzero rows and columns, define
\begin{equation}
 \begin{split}
 \mathcal U(M_A)
 &:=\max_r\min\!\left\{\sqrt{k}\,2^{M_A},\,
     2^{M_A-1}\frac{\norm{A_{r,:}}_2}{h_r}+\frac{\sqrt{k}}2\right\},\\
 \mathcal V(M_B)
 &:=\max_t\min\!\left\{\sqrt{k}\,2^{M_B},\,
     2^{M_B-1}\frac{\norm{B_{:,t}}_2}{g_t}+\frac{\sqrt{k}}2\right\},\\
 \mathcal T_{\mathrm{norm}}(M_A,M_B)
 &:=\mathcal U(M_A)\mathcal V(M_B).
 \end{split}
 \label{eq:oz2-gemm-crt-certificate}
\end{equation}
A maximum over an empty set is zero.
Round-to-nearest integer quantization gives \(\norm{Q_{r,:}}_2\le 2^{M_A-1}\norm{A_{r,:}}_2/h_r+\sqrt{k}/2\) and \(\norm{Q_{r,:}}_2\le\sqrt{k}\,2^{M_A}\), and similarly for \(W\).
Hence Cauchy--Schwarz yields
\begin{equation}
 \max_{r,t}\abs{(QW)_{rt}}
 \le\mathcal T_{\mathrm{norm}}(M_A,M_B).
 \label{eq:oz2-gemm-crt-norm-bound}
\end{equation}
This strategy requires only \(O((m+n)k)\) row and column reductions.

\paragraph{Auxiliary low-precision GEMM strategy for normwise stability.}
For the normwise reference matrix \(S_{rt}=\norm{A_{r,:}}_2\norm{B_{:,t}}_2\), no auxiliary matrix product is needed to form \(S\), so an additional GEMM can instead approximate the signed product \(AB\) and exploit cancellation when estimating the CRT capacity.
For nonzero rows and columns, set \(X_{r\ell}:=A_{r\ell}/h_r\) and \(Y_{\ell t}:=B_{\ell t}/g_t\), with zero rows and columns handled separately.
We assume that \(\machepslow\) is the unit roundoff for multiplication and rounding the normalized inputs to the low-precision format, and that \(\machepsmedm\) is the unit roundoff for accumulation.
For example, \(\machepslow=\)FP16/BF16 and \(\machepsmedm=\)FP32 for matrix multiplication in Tensor cores.
Additionally, we assume that there is no overflow or underflow.
Here, \(\gamma_k^{(m)}\) is defined as either \(k\machepsmedm/(1-k\machepsmedm)\) requiring \(k\machepsmedm<1\), or \((1-\machepsmedm)^{-k}-1\).
Also, we assume \(\gamma_k^{(m)}<1\).
For normwise stability, we compute one signed auxiliary low-precision GEMM, i.e.,
\begin{equation}
 \widehat Z^{(\mathrm{signed})}:=\fllow(XY).
 \label{eq:oz2-gemm-aux-signed-product}
\end{equation}
Then the standard dot product error analysis gives
\begin{equation}
 \begin{split}
 \abs{\widehat Z_{rt}^{(\mathrm{signed})}-(XY)_{rt}}
 &\le\bigl((1+\machepslow)^2(1+\gamma_k^{(m)})-1\bigr)(\abs{X}\abs{Y})_{rt}\\
 &\le\bigl((1+\machepslow)^2(1+\gamma_k^{(m)})-1\bigr)\norm{X_{r,:}}_2\norm{Y_{:,t}}_2.
 \end{split}
 \label{eq:oz2-gemm-aux-signed-error}
\end{equation}
Thus, the signed product admits the upper bound
\begin{equation}
 Z^{(\mathrm{signed})}_{rt}
 :=\abs{\widehat Z_{rt}^{(\mathrm{signed})}}
 +\bigl((1+\machepslow)^2(1+\gamma_k^{(m)})-1\bigr)\norm{X_{r,:}}_2\norm{Y_{:,t}}_2
 \ge\abs{(XY)_{rt}}.
 \label{eq:oz2-gemm-aux-signed-upper}
\end{equation}
From the definitions of \(Q\) and \(W\) in~\eqref{eq:oz2-quantized-inputs}, we can write \(Q_{r\ell}=2^{M_A-1}X_{r\ell}+\Delta Q_{r\ell}\) and \(W_{\ell t}=2^{M_B-1}Y_{\ell t}+\Delta W_{\ell t}\), where \(\abs{\Delta Q_{r\ell}}\), \(\abs{\Delta W_{\ell t}}\le1/2\).
By expanding the signed integer product, we further have
\begin{equation}
 \begin{split}
 \mathcal T_{\mathrm{signed}}(M_A,M_B)
 &:=\max_{r,t}\bigg\{2^{M_A+M_B-2}Z^{(\mathrm{signed})}_{rt}+2^{M_A-2}\norm{X_{r,:}}_1
 +2^{M_B-2}\norm{Y_{:,t}}_1+\frac{k}{4}\bigg\} \\
 &\geq \max_{r,t}\abs{\bigl(2^{M_A-1}X+\Delta Q\bigr)\bigl(2^{M_B-1}Y+\Delta W\bigr)} \\
 &=\max_{r,t}\abs{(QW)_{rt}}.
 \end{split}
 \label{eq:oz2-gemm-crt-signed-bound}
\end{equation}
The maxima in~\eqref{eq:oz2-gemm-crt-signed-bound} are over nonzero row--column pairs, and are zero if there are none.

\paragraph{Auxiliary low-precision GEMM strategy for componentwise stability.}
For componentwise accuracy, the inexpensive approximation in~\eqref{eq:oz2-gemm-componentwise-cheap} avoids explicitly computing the reference matrix \(S=\abs{A}\abs{B}\).
If instead we estimate this reference using a low-precision matrix multiplication, the required product is \(\abs{A}\abs{B}\), or equivalently \(S_{rt}=h_rg_t(\abs{X}\abs{Y})_{rt}\) in terms of the normalized matrices \(X\) and \(Y\), where \(X_{r\ell}=A_{r\ell}/h_r\) and \(Y_{\ell t}=B_{\ell t}/g_t\).
Therefore, the same nonnegative auxiliary GEMM can be reused to provide a certified lower estimate for the componentwise accuracy constraint and an upper bound for the CRT constraint, which means that it only needs to be computed once.
Specifically, we compute
\begin{equation}
 \widehat Z^{(\mathrm{gemm})}:=\fllow(\abs{X}\abs{Y}).
 \label{eq:oz2-gemm-aux-nonnegative-product}
\end{equation}
Since the inner products contain only nonnegative terms, the componentwise rounding model gives the multiplicative bounds
\begin{equation}
 \frac{\widehat Z^{(\mathrm{gemm})}_{rt}}{(1+\machepslow)^2(1+\gamma_k^{(m)})}
 \le (\abs{X}\abs{Y})_{rt}
 \le \frac{\widehat Z^{(\mathrm{gemm})}_{rt}}{(1-\machepslow)^2(1-\gamma_k^{(m)})}
 =:Z^{(\mathrm{gemm})}_{rt}.
 \label{eq:oz2-gemm-lp-estimate}
\end{equation}
After scaling by \(h_rg_t\), the lower bound can be used in the denominators of conservative accuracy coefficients to approximate \(\abs{A}\abs{B}\), while the upper bound is used for the CRT constraint.
This resembles the nonnegative BF16 auxiliary GEMM of~\cite{BCG2026}, which estimates the integer accumulator bit count \(\texttt{c\_bits}\) as discussed in Section~\ref{subsec:ozaki2-scaling-strategies}.
Similarly to~\eqref{eq:oz2-gemm-crt-signed-bound}, a certified CRT bound is
\begin{equation}
 \mathcal T_{\mathrm{gemm}}(M_A,M_B):=\max_{r,t}\bigg\{2^{M_A+M_B-2}Z^{(\mathrm{gemm})}_{rt}
 +2^{M_A-2}\frac{\norm{A_{r,:}}_1}{h_r}+2^{M_B-2}\frac{\norm{B_{:,t}}_1}{g_t}
 +\frac{k}{4}\bigg\}.
 \label{eq:oz2-gemm-crt-lp-bound}
\end{equation}
Also, the maxima in~\eqref{eq:oz2-gemm-crt-lp-bound} are over nonzero row--column pairs, and are zero if there are none.
In particular, \(\max_{r,t}\abs{(QW)_{rt}}\le\mathcal T_{\mathrm{gemm}}(M_A,M_B)\).
The auxiliary result is independent of \(M_A\) and \(M_B\), and can be reused throughout the bit-count search.

We use \(\tau\in\{\mathrm{norm},\mathrm{signed},\mathrm{gemm}\}\) for the three CRT strategies, where \(\mathrm{signed}\) denotes the normwise-oriented auxiliary GEMM and \(\mathrm{gemm}\) denotes the componentwise-oriented auxiliary GEMM, and define
\begin{equation}
 \mathcal T^{(\tau)}(M_A,M_B):=
 \begin{cases}
 \mathcal T_{\mathrm{norm}}(M_A,M_B),&\tau=\mathrm{norm},\\
 \min\{\mathcal T_{\mathrm{norm}}(M_A,M_B),\mathcal T_{\mathrm{signed}}(M_A,M_B)\},&\tau=\mathrm{signed},\\
 \min\{\mathcal T_{\mathrm{norm}}(M_A,M_B),\mathcal T_{\mathrm{gemm}}(M_A,M_B)\},&\tau=\mathrm{gemm}.
 \end{cases}
 \label{eq:oz2-gemm-crt-two-strategies}
\end{equation}
For any of these strategies, the sufficient CRT condition is
\begin{equation}
 2\mathcal T^{(\tau)}(M_A,M_B)<P_N.
 \label{eq:oz2-gemm-crt-sufficient}
\end{equation}
Taking the minimum preserves the validity of the CRT bound, while the additional low-precision GEMM must be included in the preprocessing cost.

\subsection{Parameter-selection optimization problem}
\label{subsec:oz2-gemm-optimization}
For each fixed strategy \(\tau\in\{\mathrm{norm},\mathrm{gemm},\mathrm{signed}\}\), the preprocessing cost is independent of the selected bit counts, while the integer GEMM and CRT costs increase with \(N\) as discussed in Section~\ref{subsec:ozaki2-cost-error}.
Thus, minimizing the cost within any fixed strategy amounts to finding the smallest feasible \(N\).
For either normwise or componentwise accuracy, let \(\mathcal E^{(S)}\) be defined in~\eqref{eq:oz2-gemm-general-scalar} with the corresponding reference matrix \(S\).
For each fixed \(\tau\), the joint parameter-selection problem is
\begin{equation}
 \begin{split}
 \min_{M_A,M_B,N\in\mathbb{N}}\quad& N\\
 \text{subject to}\quad
 &\mathcal E^{(S)}(M_A,M_B)\le\varepsilon_q,\\
 &2\mathcal T^{(\tau)}(M_A,M_B)<P_N=\prod_{j=1}^N p_j,\\
 &M_{\min}\leq M_A,M_B\leq M_{\max},\quad 1\leq N\leq N_{\max},
 \end{split}
 \label{eq:oz2-gemm-joint-problem}
\end{equation}
where \(p_1,\ldots,p_N\) is a ordered sequence of pairwise coprime moduli.
Here, \(M_{\min}\) and \(M_{\max}\) denote the minimum and maximum admissible fixed-point bit counts, respectively, and \(N_{\max}\) is the maximum number of CRT moduli considered.
These limits depend on the target hardware and implementation, including supported integer arithmetic, available moduli, and performance characteristics.
The optimization uses sufficient bounds on the quantization error and the integer product rather than their exact values.
For either reference matrix discussed above, \(S=0\) guarantees that the quantized product is exactly zero, so the result can be returned directly without performing a modular GEMM.

\subsection{Solving the parameter-selection problem}
\label{subsec:oz2-gemm-simplification}
For a fixed accuracy criterion \(S\) and CRT strategy \(\tau\), we solve~\eqref{eq:oz2-gemm-joint-problem} by enumerating only the bit count \(M_A\).
The key observation is that \(\mathcal E^{(S)}(M_A,M_B)\) is nonincreasing in each bit count, whereas \(\mathcal T^{(\tau)}(M_A,M_B)\) is nondecreasing.
For a fixed integer \(M_A\in[M_{\min},M_{\max}]\) satisfying \(\varepsilon_q>\alpha^{(S)}2^{-M_A}\), solving the scalar accuracy constraint~\eqref{eq:oz2-gemm-general-scalar} for \(M_B\) gives its smallest admissible value:
\begin{equation}
 M_B^{(\min)}(M_A)
 =\max\!\left\{M_{\min},\left\lceil\log_2\frac{\beta^{(S)}+\gamma^{(S)}2^{-M_A}}
 {\varepsilon_q-\alpha^{(S)}2^{-M_A}}\right\rceil\right\}.
 \label{eq:oz2-gemm-one-dimensional}
\end{equation}
A candidate \(M_A\) is discarded if the denominator is nonpositive or if \(M_B^{(\min)}(M_A)>M_{\max}\).
For every remaining \(M_A\), choosing a larger \(M_B\) cannot decrease \(\mathcal T^{(\tau)}(M_A,M_B)\) or the required number of moduli, thus only \(M_B=M_B^{(\min)}(M_A)\) needs to be considered.
We evaluate \(\mathcal T^{(\tau)}(M_A,M_B^{(\min)}(M_A))\) for all remaining integers \(M_A\), and select the pair that minimizes this function.
The smallest \(N\in\{1,\ldots,N_{\max}\}\) satisfying \(P_N>2\mathcal T^{(\tau)}(M_A,M_B^{(\min)}(M_A))\) for that pair is then the minimal feasible modulus count for~\eqref{eq:oz2-gemm-joint-problem}, provided such an \(N\) exists.
Thus, the optimization~\eqref{eq:oz2-gemm-joint-problem} requires at most \(M_{\max}-M_{\min}+1\) candidate evaluations rather than a two-dimensional search over the bit counts.

To reduce the conservatism introduced by taking the three coefficient maxima separately, one may instead enforce the original componentwise constraints~\eqref{eq:oz2-gemm-error-budget}.
For a fixed \(M_A\), provided \(\varepsilon_q S_{rt}>2^{-M_A}h_r\norm{B_{:,t}}_1\) for every \((r,t)\in\mathcal I_S\), the smallest admissible \(M_B\) becomes
\begin{equation}
M_{B}^{(\mathrm{min-cw})}(M_A)
=\max\!\biggl\{M_{\min},\biggl\lceil\log_2\max_{(r,t)\in\mathcal I_S}
\frac{g_t\norm{A_{r,:}}_1+kh_rg_t2^{-M_A}}{\varepsilon_qS_{rt}-h_r\norm{B_{:,t}}_1 2^{-M_A}}\biggr\rceil\biggr\}.
\label{eq:oz2-gemm-componentwise-one-dimensional}
\end{equation}
If any denominator is nonpositive, that \(M_A\) is infeasible; otherwise, the same one-dimensional CRT search applies with \(M_{B}^{(\mathrm{min-cw})}\) in place of \(M_B^{(\min)}\).
This componentwise formulation can only decrease or preserve the minimum feasible \(N\), but evaluating the accuracy constraint requires an \(O(mn)\) scan for each candidate \(M_A\), once \(S\) and the associated row and column quantities are available.

\begin{table}[t]
 \centering
 \caption{Computational costs of parameter selection for each accuracy constraint and CRT strategy.
 The first column gives the accuracy constraint and accuracy criterion, separated by a colon.
 The preprocessing cost column includes construction of the accuracy and CRT bounds, whereas the last column counts only the one-dimensional optimization search over at most \(M_{\max}-M_{\min}+1\) candidates, excluding preprocessing and CRT-bound evaluations.
 The inexpensive componentwise bound~\eqref{eq:oz2-gemm-componentwise-cheap} avoids forming \(S=\abs{A}\abs{B}\), but choosing \(\tau=\mathrm{gemm}\) or \(\tau=\mathrm{signed}\) still requires one auxiliary low-precision GEMM for CRT certification.
 When the componentwise reference is instead estimated by a nonnegative low-precision GEMM, the same product can be reused for \(\tau=\mathrm{gemm}\).
 The \(O(mnk)\) auxiliary GEMMs are performed in low precision, with rounding errors accounted for to obtain certified CRT upper bounds or componentwise-reference lower bounds.}
 \label{tab:oz2-gemm-constraint-cost}
 \small
 \begin{tabular}{@{}llll@{}}
  \hline
  Accuracy constraint & CRT strategy & Preprocessing cost & Search cost only \\
  \hline
  \eqref{eq:oz2-gemm-general-scalar}: Normwise & \(\tau=\mathrm{norm}\) & \(O((m+n)k)\) & \(O(M_{\max}-M_{\min}+1)\) \\
  \eqref{eq:oz2-gemm-general-scalar}: Normwise & \(\tau=\mathrm{signed}/\mathrm{gemm}\) & \(O(mnk)\) (low precision) & \(O(M_{\max}-M_{\min}+1)\) \\
  \eqref{eq:oz2-gemm-general-scalar}: Componentwise & \(\tau=\mathrm{norm}/\mathrm{gemm}\) & \(O(mnk)\) (low precision) & \(O(M_{\max}-M_{\min}+1)\) \\
  \eqref{eq:oz2-gemm-general-scalar}: Componentwise (cheap) & \(\tau=\mathrm{norm}\) & \(O((m+n)k)\) & \(O(M_{\max}-M_{\min}+1)\) \\
  \eqref{eq:oz2-gemm-general-scalar}: Componentwise (cheap) & \(\tau=\mathrm{signed}/\mathrm{gemm}\) & \(O(mnk)\) (low precision) & \(O(M_{\max}-M_{\min}+1)\) \\
  \eqref{eq:oz2-gemm-error-budget}: Normwise & \(\tau=\mathrm{norm}\) & \(O((m+n)k)\) & \(O((M_{\max}-M_{\min}+1)mn)\) \\
  \eqref{eq:oz2-gemm-error-budget}: Normwise & \(\tau=\mathrm{signed}/\mathrm{gemm}\) & \(O(mnk)\) (low precision) & \(O((M_{\max}-M_{\min}+1)mn)\) \\
  \eqref{eq:oz2-gemm-error-budget}: Componentwise & \(\tau=\mathrm{norm}/\mathrm{gemm}\) & \(O(mnk)\) (low precision) & \(O((M_{\max}-M_{\min}+1)mn)\) \\
  \hline
 \end{tabular}%
\end{table}

Table~\ref{tab:oz2-gemm-constraint-cost} compares the computational costs of selecting the optimal bit counts \(M_A\) and \(M_B\) under different accuracy requirements and relaxations of the accuracy constraints, together with the three CRT strategies.
When an additional low-precision GEMM is undesirable, using the scalar accuracy constraint~\eqref{eq:oz2-gemm-general-scalar} and the norm-based CRT bound (\(\tau=\mathrm{norm}\)) requires only \(O((m+n)k)\) preprocessing for normwise accuracy and, with the inexpensive bound~\eqref{eq:oz2-gemm-componentwise-cheap}, also for componentwise accuracy.
The one-dimensional search adds \(O(M_{\max}-M_{\min}+1)\) operations, so the overall parameter-selection cost is \(O((m+n)k+M_{\max}-M_{\min}+1)\), or \(O((m+n)k)\) when the admissible bit-count range is fixed.

\subsection{Is the componentwise accuracy constraint worthwhile?}
\label{subsec:oz2-gemm-scalar-vs-componentwise}

The original componentwise accuracy condition~\eqref{eq:oz2-gemm-error-budget} is less conservative than the scalar sufficient condition~\eqref{eq:oz2-gemm-general-scalar}, since the latter takes the maxima of the three error coefficients separately.
However, as shown in Table~\ref{tab:oz2-gemm-constraint-cost}, the componentwise condition requires an additional scan of all \(mn\) output positions for each candidate \(M_A\), whereas the scalar condition only requires evaluating three precomputed coefficients.
We now quantify how much this extra work can reduce the number of modular integer GEMMs, for a fixed reference matrix \(S\) used in both~\eqref{eq:oz2-gemm-error-budget} and~\eqref{eq:oz2-gemm-general-scalar}.

\begin{lemma}\label{lem:oz2-gemm-scalar-componentwise-gap}
Fix \(S\) and \(\varepsilon_q>0\), and suppose \(\mathcal I_S=\{(r,t):S_{rt}>0,\ A_{r,:}\neq 0,\ B_{:,t}\neq 0\}\ne\emptyset\).
Assume that, for every \((r,t)\notin\mathcal I_S\), both \((AB)_{rt}\) and \(\widehat C_{rt}\) are exactly zero.
Let \(M_{\mathrm{entry}}^*\) and \(M_{\mathrm{scalar}}^*\) denote the minimum values of \(M_A+M_B\) under the componentwise and scalar accuracy constraints, respectively, with \(M_{\min}\le M_A,M_B\le M_{\max}\).
If an optimal componentwise solution satisfies
\[
\max\{M_A,M_B\}\le M_{\max}-1,
\qquad
\min\{M_A,M_B\}\le M_{\max}-2,
\]
then
\begin{equation}
0\le M_{\mathrm{scalar}}^*-M_{\mathrm{entry}}^*\le3.
\label{eq:oz2-gemm-scalar-componentwise-bit-gap}
\end{equation}
Furthermore, fix the same CRT strategy \(\tau\in\{\mathrm{norm},\mathrm{gemm},\mathrm{signed}\}\) for both accuracy constraints, with \(\mathcal T^{(\tau)}\) defined in~\eqref{eq:oz2-gemm-crt-two-strategies}.
Let \(N_{\mathrm{entry}}^*\) and \(N_{\mathrm{scalar}}^*\) denote the respective minimum feasible modulus counts.
If an optimal componentwise solution for minimizing \(N\) satisfies the same bit-count bounds and an additional modulus \(p_{N_{\mathrm{entry}}^*+1}\ge8\) is available,
then
\begin{equation}
0\le N_{\mathrm{scalar}}^*-N_{\mathrm{entry}}^*\le1.
\label{eq:oz2-gemm-scalar-componentwise-N-gap}
\end{equation}
\end{lemma}

\begin{proof}
Since the scalar constraint is more restrictive than the componentwise constraints, it is straightforward to have \(M_{\mathrm{scalar}}^*\geq M_{\mathrm{entry}}^*\) and \(N_{\mathrm{scalar}}^*\geq N_{\mathrm{entry}}^*\). This establishes the left-hand inequalities in~\eqref{eq:oz2-gemm-scalar-componentwise-bit-gap} and~\eqref{eq:oz2-gemm-scalar-componentwise-N-gap}.
We now turn to the right-hand inequalities.

To establish the right-hand side of~\eqref{eq:oz2-gemm-scalar-componentwise-bit-gap}, we first show that both \( (M_A+1,M_B+2) \) and \( (M_A+2,M_B+1) \) meet the scalar constraint~\eqref{eq:oz2-gemm-general-scalar} if \((M_A,M_B)\) meets the componentwise constraints~\eqref{eq:oz2-gemm-error-budget} on \(\mathcal I_S\).
Notice that the three terms in~\eqref{eq:oz2-gemm-error-certificate} are nonnegative.
Thus,~\eqref{eq:oz2-gemm-error-budget} implies, by taking the maximum of each term divided by \(S_{rt}\), that
\[
 \alpha^{(S)}2^{-M_A}\le\varepsilon_q,\qquad
 \beta^{(S)}2^{-M_B}\le\varepsilon_q,\qquad
 \gamma^{(S)}2^{-(M_A+M_B)}\le\varepsilon_q.
\]
Therefore, we have
\[
 \mathcal E^{(S)}(M_A+1,M_B+2)
 =\tfrac12\alpha^{(S)}2^{-M_A}+\tfrac14\beta^{(S)}2^{-M_B}+\tfrac18\gamma^{(S)}2^{-(M_A+M_B)}
 \le\tfrac78\varepsilon_q<\varepsilon_q.
\]
Interchanging the increments proves the other claim, and then minimizing \(M_A+M_B\) gives~\eqref{eq:oz2-gemm-scalar-componentwise-bit-gap}.

For nonnegative integers \(a,b\), the CRT bounds in~\eqref{eq:oz2-gemm-crt-certificate},~\eqref{eq:oz2-gemm-crt-lp-bound}, and~\eqref{eq:oz2-gemm-crt-signed-bound} satisfy
\[
 \mathcal T^{(\tau)}(M_A+a,M_B+b)
 \le 2^{a+b}\mathcal T^{(\tau)}(M_A,M_B).
\]
Consider the shift \((M_A+1,M_B+2)\); the other shift is analogous.
If \(P_N>2\mathcal T^{(\tau)}(M_A,M_B)\), it follows that
\[
 2\mathcal T^{(\tau)}(M_A+1,M_B+2)
 \le16\mathcal T^{(\tau)}(M_A,M_B)
 <8P_N\le P_{N+1},
\]
where the last inequality uses \(p_{N+1}\ge8\).
Thus, an additional modulus suffices for the scalar-feasible shifted pair.
\end{proof}

By Lemma~\ref{lem:oz2-gemm-scalar-componentwise-gap}, the bound on the optimal modulus count difference holds separately for each fixed CRT strategy \(\tau\in\{\mathrm{norm},\mathrm{gemm},\mathrm{signed}\}\).
Thus, for the same \(S\) and the same CRT certificate, the more expensive componentwise accuracy search can reduce the optimal \(N\) by \emph{at most one}.
In contrast, the scalar search requires only \(O(M_{\max}-M_{\min}+1)\) operations, while the componentwise search incurs an additional \(O((M_{\max}-M_{\min}+1)mn)\) cost, as summarized in Table~\ref{tab:oz2-gemm-constraint-cost}.
These counts concern the accuracy search and do not include the separate cost of evaluating a CRT certificate.
Consequently, for fixed \(S\) and \(\tau\), enforcing the componentwise constraints amounts to paying an additional \(O((M_{\max}-M_{\min}+1)mn)\) cost for repeated componentwise searches in exchange for saving at most one modular integer GEMM, which costs \(O(mnk)\) arithmetic operations.
More importantly, in a heterogeneous implementation the modular integer GEMM can exploit the high throughput of GPU Tensor Cores as a Level-3 BLAS-like operation, whereas the componentwise search typically involves CPU-side and memory-intensive componentwise operations.
Thus, the extra search is unlikely to be worthwhile, particularly in block LU updates where \(m\) and \(n\) are large compared with the relatively small inner
dimension \(k\), and the admissible bit-count range is not negligible relative to \(k\).
\emph{We therefore use the scalar accuracy constraint~\eqref{eq:oz2-gemm-general-scalar} in the remainder of the paper}, while allowing different choices of the reference matrix \(S\) and CRT strategy \(\tau\) according to the required accuracy and available computational resources.

\section{Accuracy-driven Ozaki-II updates in block LU factorization}
\label{sec:oz2-block-lu}

In Section~\ref{sec:oz2-accuracy-driven}, we have formulated the optimization problem~\eqref{eq:oz2-gemm-joint-problem} for selecting the bit counts \(M_A\) and \(M_B\), together with the corresponding power-of-two scaling factors defined by~\eqref{eq:oz2-gemm-two-scales}, and have described how to solve it for general matrix multiplications.
In this section, we apply the same parameter-selection framework to the trailing matrix updates in block LU factorization, exploiting previously computed LU factors to reduce the required number of CRT moduli.
We retain the block LU algorithm and the corresponding backward error analysis from~\cite{CM2026}, using its notation \(\Acal\), \(\LL\), and \(\UU\) for the matrix and its factors.
For simplicity, the displayed algorithm in Algorithm~\ref{alg:block-LU} is the no-pivoting block formulation.

\begin{algorithm}[!tb]
\caption{The block LU factorization}
\label{alg:block-LU}
\begin{algorithmic}[1]
\REQUIRE A block size \(n_b\), and a given matrix \(\Acal\in\mathbb F^{m\times n}\) 
with \(m\geq n\),  \(m = qn_b\), and \(n = pn_b\).
\ENSURE A lower trapezoidal matrix \(\LL\in\mathbb F^{m\times n}\)
and an upper triangular matrix \(\UU\in\mathbb F^{n\times n}\)
satisfying \(\Acal = \LL\UU\).

\FOR{\(i = 1:p-1\)}
    \STATE Compute the LU factorization \(\Acal_{i:q, i} = \LL_{i:q, i}
    \UU_{i,i}\). \label{line:lu:sub-lu}
    \STATE Update \(\UU_{i, i+1:p}\) by solving the lower triangular 
    system \(\LL_{i,i} \UU_{i, i+1:p} = \Acal_{i, i+1:p}\). \label{line:lu:tr-solver}
    \STATE Update trailing submatrix by \(\Acal_{i+1:q, i+1:p} \gets 
    \Acal_{i+1:q, i+1:p} - \LL_{i+1:q, i} \UU_{i, i+1:p}\). \label{line:update_trail}
\ENDFOR
\STATE Compute the LU factorization \(\Acal_{p:q, p} = \LL_{p:q, p}
\UU_{p,p}\).
\end{algorithmic}
\end{algorithm}

The following corollary states the blockwise error result established in~\cite{CM2026}.
It applies both to the standard notation \(\gamma_j=j\macheps/(1-j\macheps)\) assuming \(j\macheps<1\) and to the alternative definition \(\gamma_j=(1-\macheps)^{-j}-1\) proposed in~\cite{CMS2026}, which does not require the restriction \(j\macheps<1\).

\begin{corollary} \label{cor:block-lu}
    Let \(\LL\in\mathbb{F}^{m\times n}\) and \(\UU\in\mathbb{F}^{n\times n}\) denote a lower trapezoidal matrix and an upper triangular matrix, respectively.
    Assume that \(\Acal = \LL\UU\) is computed by Algorithm~\ref{alg:block-LU}.
    Also, assume that Line~\ref{line:update_trail} in
    Algorithm~\ref{alg:block-LU} satisfies
    \begin{align} \label{eq:cor:blocklu:update-trail}
        \Acalhat^{(i-1)}_{i+1:q,i+1:p}
        - \LLhat_{i+1:q,i}\UUhat_{i,i+1:p}
        &= \Acalhat^{(i)}_{i+1:q,i+1:p}
        + \bigl(\Delta\bigl(\LL_{i+1:q,i}\UU_{i,i+1:p}\bigr)^{(\mathtt{gemm})}(n_b)\bigr)^{(i)}
        \notag\\
        &\quad
        + \bigl(\Delta\Acal^{(i-1)}_{i+1:q,i+1:p}\bigr)^{(\mathtt{gemm})},
    \end{align}
    where \(\Acalhat^{(0)}_{i+1:q,i+1:p}:=\Acal_{i+1:q,i+1:p}\) and \(\abs{\bigl(\Delta\Acal^{(i-1)}_{i+1:q,i+1:p}\bigr)^{(\mathtt{gemm})}}\leq\macheps\abs{\Acalhat^{(i-1)}_{i+1:q,i+1:p}}\).
    Then there exists \(\Delta(\LL\UU)^{(\mathtt{getrf})}(n,n_b)\) such that
    \begin{equation} \label{eq:blocklu:getrf}
        \Acal + \Delta(\LL\UU)^{(\mathtt{getrf})}(n,n_b) = \LLhat\UUhat,
    \end{equation}
    where, for \(i=1,\ldots,q\), \(j=1,\ldots,p\), and \(s=\min\{i,j\}\),
    \begin{equation} \label{eq:blocklu:getrf-trackable}
    \begin{split}
        \abs{\Delta(\LL\UU)^{(\mathtt{getrf})}_{i,j}(n,n_b)}
        \leq{}&(1+\gamma_{s-1})\left(
        \sum_{k=1}^{s-1}
        \abs{\bigl(\Delta(\LL_{i,k}\UU_{k,j})^{(\mathtt{gemm})}(n_b)\bigr)^{(k)}}
        +\gamma_{n_b}\abs{\LLhat_{i,s}}\abs{\UUhat_{s,j}}\right)
        \\
        &+\gamma_{s-1}
        \abs{\LLhat_{i,1:s}}\abs{\UUhat_{1:s,j}}.
    \end{split}
    \end{equation}
\end{corollary}

In the following, both \(L\) and \(\LL\) are used to denote the same factor, and likewise \(U\) and \(\UU\).
We use \(\LL\), \(\UU\) for blocks and block submatrices, and \(L\), \(U\) for individual entries and scalar row or column segments.
Accordingly, \(\Delta(\LL\UU)^{(\mathtt{getrf})}\) denotes the block-level error matrix, whereas \(\Delta(LU)^{(\mathtt{getrf})}_{rt}\) denotes its scalar entry at global row \(r\) and column \(t\).

For the Ozaki-II product in Line~\ref{line:update_trail}, let \(\widetilde C^{(i)}\) denote the exactly rescaled quantized product and \(\hat C^{(i)}\) the computed product in precision \(\macheps\).
We define the quantization error in this trailing product by
\begin{equation}
 \bigl(\Delta(\LL_{i+1:q,i}\UU_{i,i+1:p})^{(\mathtt{quan})}(n_b)\bigr)^{(i)}
 :=\widetilde C^{(i)}-\LLhat_{i+1:q,i}\UUhat_{i,i+1:p}.
 \label{eq:oz2-lu-quantization-error}
\end{equation}
For a scalar entry \((r,t)\), this is
\begin{equation}
 \bigl(\Delta(L_{r,(i-1)n_b+1:in_b}U_{(i-1)n_b+1:in_b,t})^{(\mathtt{quan})}(n_b)\bigr)^{(i)}
 =\widetilde C^{(i)}_{r-in_b,t-in_b}-\hat L_{r,(i-1)n_b+1:in_b}\hat U_{(i-1)n_b+1:in_b,t}.
 \label{eq:oz2-lu-quantization-error-entry}
\end{equation}
Assigning the rounding error in the subsequent subtraction as in~\eqref{eq:cor:blocklu:update-trail} gives the componentwise bound
\begin{equation}
 \begin{split}
 &\abs{\bigl(\Delta(\LL_{i+1:q,i}\UU_{i,i+1:p})^{(\mathtt{gemm})}(n_b)\bigr)^{(i)}} \\
 &\qquad\leq (1+\macheps)^2\abs{\bigl(\Delta(\LL_{i+1:q,i}\UU_{i,i+1:p})^{(\mathtt{quan})}(n_b)\bigr)^{(i)}}
 +(2\macheps+\macheps^2)\abs{\LLhat_{i+1:q,i}}\abs{\UUhat_{i,i+1:p}},
 \end{split}
 \label{eq:oz2-lu-update-rounding}
\end{equation}
where \(\bigl(\Delta(\LL_{i+1:q,i}\UU_{i,i+1:p})^{(\mathtt{gemm})}(n_b)\bigr)^{(i)}\) includes both the matrix multiplication error and the contribution from the subsequent trailing subtraction associated with \(\hat C^{(i)}\).
Thus, the bit counts only need to control the quantization term.
The remaining error contributions from output rounding and trailing subtraction are already of \(O(\macheps)\).

As shown in~\eqref{eq:blocklu:getrf-trackable} of Corollary~\ref{cor:block-lu}, the errors from the individual GEMMs contribute to the final block LU backward error together with the standard rounding term
\[
\gamma_{s-1}
\abs{\LLhat_{i,1:s}}\abs{\UUhat_{1:s,j}}.
\]
Therefore, the GEMM errors, i.e., \(\bigl(\Delta(\LL_{i+1:q,i}\UU_{i,i+1:p})^{(\mathtt{quan})}(n_b)\bigr)^{(i)}\), need not be small relative to the current block product alone.
Instead, they can be controlled relative to the previously computed LU factors.

\subsection{Normwise stability}
\label{subsec:oz2-lu-normwise}
For normwise stability, the GEMM parameter-selection problem has already been formulated in~\eqref{eq:oz2-gemm-joint-problem}.
The only task here is to construct its accuracy reference \(S\) from the LU factors available at the current iteration.
We describe the reference construction and the algorithm in exact arithmetic, and account for the rounding errors in the reference and the LU updates in the theorem and its proof.
To motivate the reference construction, we first derive a normwise form of~\eqref{eq:blocklu:getrf-trackable}.
For a global scalar entry \((r,t)\) in block \((i,j)\), with \(s=\min\{i,j\}\), the Cauchy--Schwarz inequality gives
\begin{equation}
 \begin{split}
 \abs{\Delta(LU)^{(\mathtt{getrf})}_{rt}(n,n_b)}
 &\le (1+\gamma_{s-1})\sum_{k=1}^{s-1}
 \abs{\bigl(\Delta(L_{r,(k-1)n_b+1:kn_b}U_{(k-1)n_b+1:kn_b,t})^{(\mathtt{gemm})}(n_b)\bigr)^{(k)}}\\
 &\quad+\bigl((1+\gamma_{s-1})\gamma_{n_b}+\gamma_{s-1}\bigr)
 \norm{\hat L_{r,1:sn_b}}_2\norm{\hat U_{1:sn_b,t}}_2.
 \end{split}
 \label{eq:oz2-lu-normwise-trackable}
\end{equation}
The prefix-norm product in~\eqref{eq:oz2-lu-normwise-trackable} motivates the following construction of the normwise reference.

At iteration \(i\), the prefix norms for \(r\) and \(t\) in the active trailing submatrix satisfy
\begin{equation}
 \begin{split}
 \norm{L_{r,(i-1)n_b+1:in_b}}_2&\le\norm{L_{r,1:in_b}}_2\le\norm{L_{r,:}}_2,\\
 \norm{U_{(i-1)n_b+1:in_b,t}}_2&\le\norm{U_{1:in_b,t}}_2\le\norm{U_{:,t}}_2.
 \end{split}
 \label{eq:oz2-lu-prefix-norms}
\end{equation}
These prefix norms can be updated recursively using the new panels, without revisiting the earlier factor entries, i.e.,
\begin{equation}
 \begin{split}
 \norm{L_{r,1:in_b}}_2^2&=\norm{L_{r,1:(i-1)n_b}}_2^2+\norm{L_{r,(i-1)n_b+1:in_b}}_2^2,\\
 \norm{U_{1:in_b,t}}_2^2&=\norm{U_{1:(i-1)n_b,t}}_2^2+\norm{U_{(i-1)n_b+1:in_b,t}}_2^2.
 \end{split}
 \label{eq:oz2-lu-prefix-recursion}
\end{equation}
At iteration \(i\), the active block reference is \(\Scal_{i+1:q,i+1:p}\), whose scalar entries are defined by
\begin{equation}
 S_{rt}=\norm{L_{r,1:in_b}}_2\norm{U_{1:in_b,t}}_2,
 \qquad r=in_b+1,\dotsc,m,\quad t=in_b+1,\dotsc,n.
 \label{eq:oz2-lu-normwise-reference}
\end{equation}

For~\eqref{eq:oz2-gemm-joint-problem}, the current GEMM inputs are \(A=\LL_{i+1:q,i}\), \(B=\UU_{i,i+1:p}\), and \(k=n_b\), with the reference matrix \(\Scal_{i+1:q,i+1:p}\) from~\eqref{eq:oz2-lu-normwise-reference}.
The coefficients \(\alpha^{(S)}\), \(\beta^{(S)}\), and \(\gamma^{(S)}\) and the parameter-selection procedure are those of~\eqref{eq:oz2-gemm-general-scalar} and Section~\ref{subsec:oz2-gemm-simplification}.
The CRT bound \(\mathcal T^{(\tau)}\) in~\eqref{eq:oz2-gemm-crt-two-strategies} is evaluated using the current panel matrices \(\LL_{i+1:q,i}\) and \(\UU_{i,i+1:p}\).
For \(\tau=\mathrm{norm}\), only panel norms are required; for \(\tau=\mathrm{signed}\), the auxiliary low-precision product is used for the CRT bound, while the accuracy reference still comes from the stored prefix norms.
For normwise accuracy, \(\tau=\mathrm{gemm}\) is generally less attractive than \(\tau=\mathrm{signed}\): both require one auxiliary low-precision GEMM, but the signed product can exploit cancellation and often yields a tighter CRT bound.
The algorithm is summarized in Algorithm~\ref{alg:oz2-lu-normwise-adaptive}, and Theorem~\ref{thm:oz2-lu-normwise-adaptive} establishes its normwise backward stability, accounting also for rounding errors in the evaluation of the prefix norms and the reference matrix.

\begin{algorithm}[!tb]
\caption{Block LU with normwise adaptive Ozaki-II trailing updates}
\label{alg:oz2-lu-normwise-adaptive}
\begin{algorithmic}[1]
\REQUIRE A block size \(n_b\), a given matrix \(\Acal\in\mathbb F^{m\times n}\) with \(m\geq n\),  \(m = qn_b\), and \(n = pn_b\), tolerance \(\varepsilon_q>0\), bit-count limits \(M_{\min},M_{\max}\), modulus limit \(N_{\max}\), and \(\tau\in\{\mathrm{norm},\mathrm{signed},\mathrm{gemm}\}\).
\ENSURE A lower trapezoidal matrix \(\LL\in\mathbb F^{m\times n}\) and an upper triangular matrix \(\UU\in\mathbb F^{n\times n}\) satisfying \(\Acal = \LL\UU\).

\STATE \(d_r^{(L)} = 0\) for \(r=1,\dotsc,m\), and \(d_t^{(U)} = 0\) for \(t=1,\dotsc,n\).
\FOR{\(i = 1:p-1\)}
    \STATE Compute the LU factorization \(\Acal_{i:q, i} = \LL_{i:q, i} \UU_{i,i}\).
    \STATE Update \(\UU_{i, i+1:p}\) by solving the lower triangular system \(\LL_{i,i} \UU_{i, i+1:p} = \Acal_{i, i+1:p}\).
    \STATE \(d_r^{(L)}\gets d_r^{(L)}+\norm{L_{r,(i-1)n_b+1:in_b}}_2^2\) for \(r=in_b+1,\dotsc,m\).
    \STATE \(d_t^{(U)}\gets d_t^{(U)}+\norm{U_{(i-1)n_b+1:in_b,t}}_2^2\) for \(t=in_b+1,\dotsc,n\).
    \STATE Update \(\Scal_{i+1:q,\,i+1:p}\) by \(S_{rt}\gets\sqrt{d_r^{(L)}d_t^{(U)}}\) for \(r=in_b+1,\dotsc,m\) and \(t=in_b+1,\dotsc,n\).
    \STATE Select \((M_A^{(i)},M_B^{(i)},N^{(i)})\) by~\eqref{eq:oz2-gemm-joint-problem} with the fixed CRT strategy \(\tau\) and the reference matrix \(\Scal_{i+1:q,\,i+1:p}\), where \(A=\LL_{i+1:q,i}\), \(B=\UU_{i,i+1:p}\), and \(k=n_b\) in~\eqref{eq:oz2-gemm-joint-problem}.
    \STATE Update trailing submatrix by \(\Acal_{i+1:q,i+1:p}\gets\Acal_{i+1:q,i+1:p}-\LL_{i+1:q,i}\UU_{i,i+1:p}\), where \(\LL_{i+1:q,i}\UU_{i,i+1:p}\) is computed by Ozaki-II with \((M_A^{(i)},M_B^{(i)})\) and \(N^{(i)}\) CRT moduli. \label{line:normwise:ozaki}
\ENDFOR
\STATE Compute the LU factorization \(\Acal_{p:q, p} = \LL_{p:q, p}\UU_{p,p}\).
\end{algorithmic}
\end{algorithm}

\begin{theorem}\label{thm:oz2-lu-normwise-adaptive}
Let \(\LL\in\mathbb{F}^{m\times n}\) and \(\UU\in\mathbb{F}^{n\times n}\) denote a lower trapezoidal matrix and an upper triangular matrix, respectively.
Assume that \(\Acal = \LL\UU\) is computed by Algorithm~\ref{alg:oz2-lu-normwise-adaptive}.
Also, for matrix multiplications computed by Ozaki-II in Line~\ref{line:normwise:ozaki}, assume round-to-nearest integer quantization with the power-of-two scales~\eqref{eq:oz2-gemm-two-scales}, exact integer GEMMs and CRT reconstruction, and one correctly rounded conversion of the exact rescaled product to working precision \(\macheps\), with no overflow or underflow invalidating these error bounds.
Assume that all operations other than matrix multiplication use working precision \(\macheps\).
Then there exists \(\Delta(\LL\UU)^{(\mathtt{getrf})}(n,n_b)\) such that~\eqref{eq:blocklu:getrf} holds, where, for every global entry \((r,t)\) in block \((i,j)\) with \(s=\min\{i,j\}\), the following bound holds:
\begin{equation}
\begin{split}
\abs{\Delta(LU)^{(\mathtt{getrf})}_{rt}(n,n_b)}
&\leq\Bigl((1+\gamma_{s-1})\bigl((s-1)(1+\macheps)^2\varepsilon_q(1+\macheps)^{n_b+p+1} \\
&\quad+2\macheps+\macheps^2+\gamma_{n_b}\bigr)+\gamma_{s-1}\Bigr)
\norm{\hat L_{r,1:sn_b}}_2\norm{\hat U_{1:sn_b,t}}_2,
\end{split}
\label{eq:oz2-lu-normwise-final-bound}
\end{equation}
where \((1+\macheps)^{n_b+p+1}\le 1+2(n_b+p+1)\macheps\) if assuming that \((n_b+p+1)\macheps<1\).
In particular, if \((n_b+p+1)\macheps<1\) and \(\varepsilon_q=O(\macheps)\), then
\begin{equation*}
\abs{\Delta(LU)^{(\mathtt{getrf})}_{rt}(n,n_b)}\leq O(\macheps)\norm{\hat L_{r,:}}_2\norm{\hat U_{:,t}}_2.
\label{eq:oz2-lu-normwise-algorithm-bound}
\end{equation*}
\end{theorem}

\begin{proof}
By the normwise bound~\eqref{eq:oz2-lu-normwise-trackable}, the local update bound~\eqref{eq:oz2-lu-update-rounding}, and the quantization budget~\eqref{eq:oz2-gemm-error-budget}, it suffices to bound the computed reference in terms of the prefix norms of the computed factors.
Let \(\widehat d_r^{(L)}\) and \(\widehat d_t^{(U)}\) denote the stored squared prefix norms after their updates at iteration \(i\).
By standard rounding error analysis, we have
\begin{equation}
\begin{split}
0\le\widehat d_r^{(L)}&\le(1+\macheps)^{n_b+i}\norm{\hat L_{r,1:in_b}}_2^2,\\
0\le\widehat d_t^{(U)}&\le(1+\macheps)^{n_b+i}\norm{\hat U_{1:in_b,t}}_2^2.
\end{split}
\end{equation}
The multiplication and square root in the construction of the reference introduce two additional error factors, so that, for \(i\le p-1\),
\begin{equation}
0\le\widehat S_{rt}\le(1+\macheps)^{3/2}\sqrt{\widehat d_r^{(L)}\widehat d_t^{(U)}}
\le(1+\macheps)^{n_b+p+1}\norm{\hat L_{r,1:in_b}}_2\norm{\hat U_{1:in_b,t}}_2.
\label{eq:oz2-lu-normwise-computed-reference}
\end{equation}
By the assumed accuracy bound for the actual reference, we have
\begin{equation}
 \abs{\bigl(\Delta(\LL_{i+1:q,i}\UU_{i,i+1:p})^{(\mathtt{quan})}(n_b)\bigr)^{(i)}}
 \le\varepsilon_q\widehat{\Scal}_{i+1:q,i+1:p}.
 \label{eq:oz2-lu-local-target}
\end{equation}
It follows from~\eqref{eq:oz2-lu-update-rounding} that the local GEMM error is bounded, componentwise on the active trailing submatrix, by
\begin{equation}
 \abs{\bigl(\Delta(\LL_{i+1:q,i}\UU_{i,i+1:p})^{(\mathtt{gemm})}(n_b)\bigr)^{(i)}}
 \le(1+\macheps)^2\varepsilon_q\widehat{\Scal}_{i+1:q,i+1:p}
 +(2\macheps+\macheps^2)\abs{\LLhat_{i+1:q,i}}\abs{\UUhat_{i,i+1:p}}.
 \label{eq:oz2-lu-required-update-bound}
\end{equation}
The second terms from different updates involve disjoint block segments and satisfy, for any final scalar entry \((r,t)\),
\begin{equation}
 \sum_{k=1}^{s-1}\norm{\hat L_{r,(k-1)n_b+1:kn_b}}_2\norm{\hat U_{(k-1)n_b+1:kn_b,t}}_2
 \le\norm{\hat L_{r,1:sn_b}}_2\norm{\hat U_{1:sn_b,t}}_2.
 \label{eq:oz2-lu-disjoint-products}
\end{equation}
Substituting~\eqref{eq:oz2-lu-normwise-computed-reference} and~\eqref{eq:oz2-lu-required-update-bound} into~\eqref{eq:oz2-lu-normwise-trackable}, and using~\eqref{eq:oz2-lu-disjoint-products} for the absolute terms of the block product, gives~\eqref{eq:oz2-lu-normwise-final-bound}.
\end{proof}

\subsection{Componentwise accuracy}
\label{subsec:oz2-lu-componentwise}
To achieve componentwise accuracy, we likewise use the parameter-selection optimization problem~\eqref{eq:oz2-gemm-joint-problem}. Together, 
\eqref{eq:oz2-gemm-joint-problem} and Corollary~\ref{cor:block-lu} show that it suffices to construct a nonnegative reference \(S\) from the accumulated LU history \(\abs{\LL_{i,1:s}}\abs{\UU_{1:s,j}}\), motivated by~\eqref{eq:blocklu:getrf-trackable}.
As mentioned at the beginning of Section~\ref{sec:oz2-block-lu}, ordinary capital letters and their calligraphic counterparts represent the same matrices, where subscripts on ordinary capitals refer to scalar entries or segments of rows or columns, while subscripts on calligraphic capitals refer to block submatrices.

As in the normwise case, we describe the reference construction and the algorithm in exact arithmetic and defer its rounding error analysis to the theorem and proof.
For the current update, define the nonnegative block product
\begin{equation}
 \HH^{(i)}:=\abs{\LL_{i+1:q,i}}\abs{\UU_{i,i+1:p}}.
 \label{eq:oz2-lu-componentwise-absolute-product}
\end{equation}
The block indices of \(\HH^{(i)}\) are inherited from the active trailing submatrix, and its evaluation requires one auxiliary low-precision GEMM when \(i=1\) or \(\tau=\mathrm{gemm}\).

The first update uses \(\HH^{(1)}\) as its reference.
If a second update is required, initialize the history on its active submatrix by \(\GG_{3:q,3:p}\gets(\HH^{(1)})_{3:q,3:p}\).
At iteration \(i\), the reference block \(\Scal^{(i)}:=\Scal_{i+1:q,i+1:p}\) is defined by
\begin{equation}
 \Scal^{(i)}=\begin{cases}
 \HH^{(1)},&i=1,\\
 \GG_{i+1:q,i+1:p},&i\ge2,\ \tau\in\{\mathrm{norm},\mathrm{signed}\},\\
 \GG_{i+1:q,i+1:p}+\HH^{(i)},&i\ge2,\ \tau=\mathrm{gemm}.
 \end{cases}
 \label{eq:oz2-lu-componentwise-reference}
\end{equation}
After the \(i\)th update, maintain the history by
\begin{equation}
 \GG_{i+1:q,i+1:p}\gets\begin{cases}
 \GG_{i+1:q,i+1:p}+\abs{\LL_{i+1:q, i} \UU_{i, i+1:p}},&\tau\in\{\mathrm{norm},\mathrm{signed}\},\\
 \GG_{i+1:q,i+1:p}+\HH^{(i)},&\tau=\mathrm{gemm},
 \end{cases}\qquad i\ge2.
 \label{eq:oz2-lu-componentwise-history}
\end{equation}
The product \(\LL_{i+1:q,i}\UU_{i,i+1:p}\) is already available from the trailing update and therefore requires no additional GEMM.

Thus, in~\eqref{eq:oz2-gemm-joint-problem}, we use \(A=\LL_{i+1:q,i}\), \(B=\UU_{i,i+1:p}\), \(k=n_b\), and the active reference block \(S=\Scal^{(i)}\) from~\eqref{eq:oz2-lu-componentwise-reference}.
Its scalar entries \(S_{rt}^{(i)}\) use the global row and column indices of the active block.
The coefficients in~\eqref{eq:oz2-gemm-general-coefficients} and the scalar accuracy constraint~\eqref{eq:oz2-gemm-general-scalar} can then be used to select the bit counts for the current trailing update, following the procedure in Section~\ref{subsec:oz2-gemm-simplification}.

For \(\tau=\mathrm{norm}\) or \(\tau=\mathrm{signed}\), the history from the second update is updated by the already available \(\abs{\LL_{i+1:q, i} \UU_{i, i+1:p}}\), with no additional nonnegative auxiliary GEMM beyond the first one used to initialize the reference.
For \(\tau=\mathrm{gemm}\), the \emph{same} auxiliary nonnegative low-precision GEMM used to evaluate \(\HH^{(i)}\) can also be reused to construct the CRT bound~\eqref{eq:oz2-gemm-crt-two-strategies}, after accounting for the power-of-two normalization.
Thus, no separate auxiliary GEMM is needed solely for constructing~\(S\).
As indicated by~\eqref{eq:blocklu:getrf-trackable}, choosing \(\varepsilon_q=O(\macheps)\) is consistent with the componentwise LU backward-error target.
The algorithm is summarized in Algorithm~\ref{alg:oz2-lu-componentwise-adaptive}.

\begin{algorithm}[!tb]
\caption{Block LU with componentwise adaptive Ozaki-II trailing updates}
\label{alg:oz2-lu-componentwise-adaptive}
\begin{algorithmic}[1]
\REQUIRE A block size \(n_b\), a given matrix \(\Acal\in\mathbb F^{m\times n}\) with \(m\geq n\),  \(m = qn_b\), and \(n = pn_b\), tolerance \(\varepsilon_q>0\), bit-count limits \(M_{\min},M_{\max}\), modulus limit \(N_{\max}\), and \(\tau\in\{\mathrm{norm},\mathrm{signed},\mathrm{gemm}\}\).
\ENSURE A lower trapezoidal matrix \(\LL\in\mathbb F^{m\times n}\) and an upper triangular matrix \(\UU\in\mathbb F^{n\times n}\) satisfying \(\Acal = \LL\UU\).

\STATE \(\GG=0\).
\FOR{\(i = 1:p-1\)}
    \STATE Compute the LU factorization \(\Acal_{i:q, i} = \LL_{i:q, i} \UU_{i,i}\).
    \STATE Update \(\UU_{i, i+1:p}\) by solving the lower triangular system \(\LL_{i,i} \UU_{i, i+1:p} = \Acal_{i, i+1:p}\).
    \STATE Evaluate \(\HH^{(i)}\) by a nonnegative auxiliary low-precision GEMM if \(i=1\) or \(\tau=\mathrm{gemm}\), and form \(\Scal_{i+1:q,\,i+1:p}\) by~\eqref{eq:oz2-lu-componentwise-reference} using the history \(\GG_{i+1:q,\,i+1:p}\).
    \STATE Select \((M_A^{(i)},M_B^{(i)},N^{(i)})\) by~\eqref{eq:oz2-gemm-joint-problem} with the fixed CRT strategy \(\tau\) and the reference matrix \(\Scal_{i+1:q,\,i+1:p}\), where \(A=\LL_{i+1:q,i}\), \(B=\UU_{i,i+1:p}\), and \(k=n_b\) in~\eqref{eq:oz2-gemm-joint-problem}.
    \STATE Update trailing submatrix by \(\Acal_{i+1:q,i+1:p}\gets\Acal_{i+1:q,i+1:p}-\LL_{i+1:q,i}\UU_{i,i+1:p}\), where \(\LL_{i+1:q,i}\UU_{i,i+1:p}\) is computed by Ozaki-II with \((M_A^{(i)},M_B^{(i)})\) and \(N^{(i)}\) CRT moduli.  \label{line:componentwise:ozaki}
    \IF{\(i=1\)}
    \STATE Initialize \(\GG_{3:q,3:p}\gets(\HH^{(1)})_{3:q,3:p}\).
    \ELSE
    \STATE Update \(\GG\) by~\eqref{eq:oz2-lu-componentwise-history}.
    \ENDIF
\ENDFOR
\STATE Compute the LU factorization \(\Acal_{p:q, p} = \LL_{p:q, p}\UU_{p,p}\).
\end{algorithmic}
\end{algorithm}

The next theorem establishes the componentwise backward stability of Algorithm~\ref{alg:oz2-lu-componentwise-adaptive}, accounting for rounding errors in the low-precision evaluation of \(\HH^{(i)}\) and in the accumulation of the nonnegative history in working precision \(\macheps\).

\begin{theorem}\label{thm:oz2-lu-componentwise-adaptive}
Let \(\LL\in\mathbb{F}^{m\times n}\) and \(\UU\in\mathbb{F}^{n\times n}\) denote a lower trapezoidal matrix and an upper triangular matrix, respectively.
Assume that \(\Acal=\LL\UU\) is computed by Algorithm~\ref{alg:oz2-lu-componentwise-adaptive}.
For matrix multiplications computed by Ozaki-II in Line~\ref{line:componentwise:ozaki}, assume round-to-nearest integer quantization with the power-of-two scales~\eqref{eq:oz2-gemm-two-scales}, exact integer GEMMs and CRT reconstruction, and one correctly rounded conversion of the exact rescaled product to working precision \(\macheps\), with no overflow or underflow invalidating the error bounds.
Assume that the auxiliary nonnegative low-precision GEMMs use input precision \(\machepslow\) and accumulation precision \(\machepsmedm\), that the standard rounding error analysis applies without overflow or underflow, and that nonnegative history additions are performed in working precision \(\macheps\).
Set \(\rho=(1+\macheps)^2\bigl((1+\machepslow)^2(1+\gamma_{n_b}^{(m)})+\varepsilon_q\bigr)\).
Then there exists \(\Delta(\LL\UU)^{(\mathtt{getrf})}(n,n_b)\) such that~\eqref{eq:blocklu:getrf} holds, where, for every global entry \((r,t)\) in block \((i,j)\) with \(s=\min\{i,j\}\), the following bound holds:
\begin{equation}
\begin{split}
\abs{\Delta(LU)^{(\mathtt{getrf})}_{rt}(n,n_b)} 
&\leq \Bigl((1+\gamma_{s-1})\Bigl((s-1)(1+\macheps)^2\varepsilon_q\rho^{p-1} \\
&\quad+2\macheps+\macheps^2+\gamma_{n_b}\Bigr)+\gamma_{s-1}\Bigr)(\abs{\LLhat}\abs{\UUhat})_{rt},
\end{split}
\label{eq:oz2-lu-componentwise-algorithm-bound}
\end{equation}
where \(\rho^{p-1}\le 1+2(p-1)(\rho-1)\) if \((p-1)(\rho-1)<1\).
In particular, if \((p-1)(\rho-1)<1\) and \(\varepsilon_q=O(\macheps)\), then \(\abs{\Delta(\LL\UU)^{(\mathtt{getrf})}}\le O(\macheps)\abs{\LLhat}\abs{\UUhat}\).
\end{theorem}

\begin{proof}
By Corollary~\ref{cor:block-lu}, the GEMM error bound~\eqref{eq:oz2-lu-update-rounding}, the Ozaki-II GEMM error bound~\eqref{eq:oz2-gemm-total-certificate}, and the quantization budget~\eqref{eq:oz2-gemm-error-budget}, it remains only to bound the computed reference \(\widehat{\Scal}^{(i)}\) in terms of \(\abs{\LLhat}\abs{\UUhat}\).

Write \(\widehat{\GG}^{(i)}\) for the stored history before update \(i\), and let \(\widetilde{\HH}^{(i)}=\abs{\LLhat_{i+1:q,i}}\abs{\UUhat_{i,i+1:p}}\).
All history inequalities below are understood entrywise after restriction to the next active trailing submatrix.
Let \(\widehat{\HH}^{(i)}=\fllow\!\left(\abs{\LLhat_{i+1:q,i}}\abs{\UUhat_{i,i+1:p}}\right)\).
By the low-precision input-conversion and accumulation error bounds, \(0\le\widehat{\HH}^{(i)}\le(1+\machepslow)^2(1+\gamma_{n_b}^{(m)})\widetilde{\HH}^{(i)}\) entrywise.
Let \(\hat C^{(i)}\) denote the product computed by Ozaki-II and reused in the history update for \(\tau\in\{\mathrm{norm},\mathrm{signed}\}\).
By~\eqref{eq:oz2-gemm-total-certificate} and~\eqref{eq:oz2-gemm-error-budget},
\begin{equation} \label{eq:cw-thm-proof:Chat}
\abs{\hat C^{(i)}}\le(1+\macheps)(\widetilde{\HH}^{(i)}+\varepsilon_q\widehat{\Scal}^{(i)}).
\end{equation}
At the first update, \(0\le\widehat{\Scal}^{(1)}=\widehat{\HH}^{(1)}\le(1+\machepslow)^2(1+\gamma_{n_b}^{(m)})\widetilde{\HH}^{(1)}\), and, if a second update is required, its history is initialized by \(\widehat{\GG}^{(2)}=(\widehat{\HH}^{(1)})_{3:q,3:p}\le(1+\machepslow)^2(1+\gamma_{n_b}^{(m)})\widetilde{\HH}^{(1)}_{3:q,3:p}\).

For \(\tau\in\{\mathrm{norm},\mathrm{signed}\}\) and \(i\ge2\), we have \(\widehat{\Scal}^{(i)}=\widehat{\GG}^{(i)}\) by~\eqref{eq:oz2-lu-componentwise-reference}.
Thus,~\eqref{eq:cw-thm-proof:Chat} and the nonnegative history addition in working precision gives
\begin{equation}
0\le\widehat{\GG}^{(i+1)}
\le(1+\macheps)\bigl(\widehat{\GG}^{(i)}+\abs{\hat C^{(i)}}\bigr)
\le\rho\bigl(\widehat{\GG}^{(i)}+\widetilde{\HH}^{(i)}\bigr),
\end{equation}
For \(\tau=\mathrm{gemm}\) and \(i\ge2\), by~\eqref{eq:oz2-lu-componentwise-reference} and~\eqref{eq:oz2-lu-componentwise-history}, both \(\widehat{\Scal}^{(i)}\) and \(\widehat{\GG}^{(i+1)}\) are computed by adding \(\widehat{\GG}^{(i)}\) and \(\widehat{\HH}^{(i)}\) in working precision, which means
\begin{equation}
0\le\widehat{\Scal}^{(i)},\ \widehat{\GG}^{(i+1)}
\le(1+\macheps)\bigl(\widehat{\GG}^{(i)}+(1+\machepslow)^2(1+\gamma_{n_b}^{(m)})\widetilde{\HH}^{(i)}\bigr)
\le\rho\bigl(\widehat{\GG}^{(i)}+\widetilde{\HH}^{(i)}\bigr).
\end{equation}
The first-update estimate and these recurrences imply by induction, for every global entry \((r,t)\) in the active trailing submatrix,
\begin{equation}
0\le\widehat S_{rt}^{(i)}
\le\rho^{i}\sum_{k=1}^{i}\widetilde{H}_{rt}^{(k)}
\le\rho^{p-1}(\abs{\LLhat}\abs{\UUhat})_{rt},
\label{eq:oz2-lu-componentwise-history-bound}
\end{equation}
where the last inequality follows because the products \(\widetilde{\HH}^{(k)}\) involve disjoint block columns and rows of the computed factors.
Finally, by~\eqref{eq:oz2-lu-update-rounding}, the local update errors are bounded by \((1+\macheps)^2\varepsilon_q\widehat{\Scal}^{(i)}+(2\macheps+\macheps^2)\widetilde{\HH}^{(i)}\).
Substituting~\eqref{eq:oz2-lu-componentwise-history-bound} into~\eqref{eq:oz2-lu-update-rounding} and using \(\sum_{k=1}^{s-1}\widetilde{H}_{rt}^{(k)}\le(\abs{\LLhat}\abs{\UUhat})_{rt}\) in~\eqref{eq:blocklu:getrf-trackable} yields~\eqref{eq:oz2-lu-componentwise-algorithm-bound}.
\end{proof}

\section{Numerical experiments}
\label{sec:experiments}

We present numerical experiments to assess the accuracy and the number of GEMMs required by the proposed parameter-selection strategies for Ozaki-II matrix multiplication in block LU factorization with partial pivoting.
In particular, we compare normwise and componentwise accuracy requirements, as well as different bounds for the capacity of the CRT reconstruction.
Throughout this section, $\macheps$ denotes the unit roundoff of IEEE double precision, and we set the prescribed accuracy to $\varepsilon=n\macheps$.
We use the quantization tolerance $\varepsilon_q=(\varepsilon-\macheps)/(1+\macheps)$ in all test strategies.

Our objective is to compare the numbers of low-precision and integer GEMMs, rather than their execution times.
Accordingly, all experiments are performed in MATLAB, without executing any matrix multiplication on real Tensor Cores.
The auxiliary low-precision GEMMs are simulated using half-precision inputs and single-precision accumulation, with no intermediate rounding of the products.
For Ozaki-II matrix multiplication, each integer matrix multiplication is simulated using double precision.

Let $\widehat L$ and $\widehat U$ denote the computed LU factors, and let $P$ denote the permutation matrix generated by partial pivoting.
The normwise and componentwise backward errors are measured, respectively, by
\[
\max_{r,t}
\frac{\abs{(PA-\widehat L\widehat U)_{rt}}}
     {\norm{\widehat L_{r,:}}_2\norm{\widehat U_{:,t}}_2},
\qquad
\max_{r,t}
\frac{\abs{(PA-\widehat L\widehat U)_{rt}}}
     {(\abs{\widehat L}\abs{\widehat U})_{rt}}.
\]
Apart from the simulated modular integer and auxiliary low-precision GEMMs, the operations in the LU factorization are performed in working precision $\macheps$.

The test matrices are generated using MATLAB's \texttt{gallery(`randsvd',n,kappa,mode)} with $m=n=256$ and block size $n_b=32$, which requires \(7\)  trailing updates.
We prescribe
\[
\kappa_2(A)\in\{10^2,10^4,10^6,10^8,10^{10},10^{12}\}
\]
and use the five singular value distributions specified by \texttt{mode}$=1,\ldots,5$.

We compare the five strategies in Table~\ref{tab:oz2-lu-experiment-strategies}, all using the scalar accuracy constraint~\eqref{eq:oz2-gemm-general-scalar} and the joint parameter selection~\eqref{eq:oz2-gemm-joint-problem}.
The strategies differ only in the construction of the accuracy reference and the choice of the CRT bound.
In all experiments, we set \(M_{\min}=1\), \(M_{\max}=120\), and \(N_{\max}=49\).
The selected bit counts satisfy \(19\le M_A\le57\) and \(19\le M_B\le62\), while the selected number of moduli satisfies \(6\le N\le16\).

\begin{table}[!tb]
\centering
\caption{The five Ozaki-II block LU strategies compared in the experiments. The last two columns give the numbers of auxiliary nonnegative and signed low-precision GEMMs, respectively, over the \(7\) trailing updates.}
\label{tab:oz2-lu-experiment-strategies}
\begin{tabular}{@{}lllcc@{}}
\hline
Strategy & Accuracy criterion & CRT strategy & Nonnegative & Signed \\
\hline
NW-norm & Normwise & $\tau=\mathrm{norm}$ & 0 & 0 \\
NW-sign & Normwise & $\tau=\mathrm{signed}$ & 0 & 7 \\
CW-norm & Componentwise (cheap) & $\tau=\mathrm{norm}$ & 1 & 0 \\
CW-sign & Componentwise (cheap) & $\tau=\mathrm{signed}$ & 1 & 7 \\
CW-gemm & Componentwise & $\tau=\mathrm{gemm}$ & 7 & 0 \\
\hline
\end{tabular}
\end{table}

\begin{figure}[!tb]
\centering
\includegraphics[width=\textwidth]{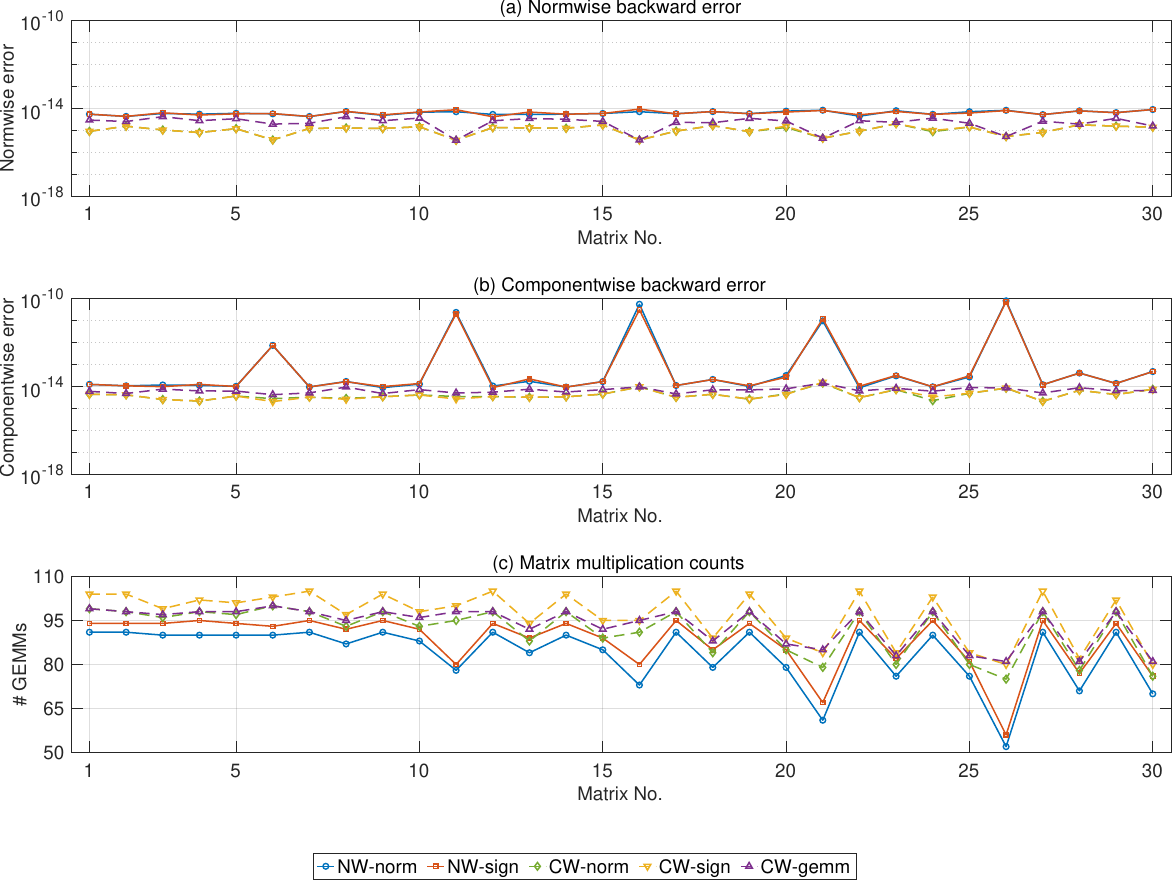}
\caption{Results for the five strategies in Table~\ref{tab:oz2-lu-experiment-strategies} on 30 test matrices.
Panels (a) and (b) show the normwise and componentwise backward errors, respectively.
Panel (c) shows the total number of GEMMs, including integer GEMMs and auxiliary low-precision GEMMs.}
\label{fig:gallery-experiments}
\end{figure}

Figure~\ref{fig:gallery-experiments} reports the final backward errors and the total number of GEMMs for all 30 matrices.
For the latter, we count each integer matrix multiplication and each auxiliary low-precision matrix multiplication.
In particular, an auxiliary multiplication reused for both a componentwise reference and a CRT bound is counted only once.
Only the GEMMs associated with trailing updates are counted; panel factorizations, triangular solves, and other operations are excluded.

From panels (a) and (b) of Figure~\ref{fig:gallery-experiments}, we observe that all five strategies achieve normwise backward errors of \(O(\macheps)\).
However, for some matrices (e.g., matrices No.~6, 11, 16, 21, and 26), the normwise strategies fail to achieve componentwise backward errors of \(O(\macheps)\), whereas the componentwise strategies consistently achieve this level of accuracy.

Regarding the number of GEMMs, we first investigate the influence of the accuracy constraints.
For a fixed CRT strategy, the normwise accuracy strategies consistently require fewer GEMMs than their componentwise counterparts.
This difference generally becomes more pronounced as the condition number of the test matrix increases, particularly for matrices with mode~1.
We next investigate the influence of the CRT strategy.
As shown in panel (c), the strategies using the less expensive CRT bound with \(\tau=\mathrm{norm}\), i.e., NW-norm and CW-norm, consistently require the fewest GEMMs within their respective accuracy criteria.
Although the additional low-precision GEMMs used to obtain tighter CRT bounds can reduce the number of integer GEMMs, the savings do not compensate for the additional GEMM calls in these experiments.
Moreover, this comparison does not account for the additional data movement associated with the auxiliary low-precision GEMMs or the potentially higher computational cost of a low-precision GEMM compared with an integer GEMM on Tensor Cores.
Therefore, unless prior knowledge of the input matrices suggests that a tighter CRT bound based on the auxiliary GEMMs can substantially reduce the number of GEMMs, we recommend using the less expensive CRT strategy with \(\tau=\mathrm{norm}\).

\begin{figure}[!tb]
\centering
\includegraphics[width=\textwidth,height=0.78\textheight,keepaspectratio]{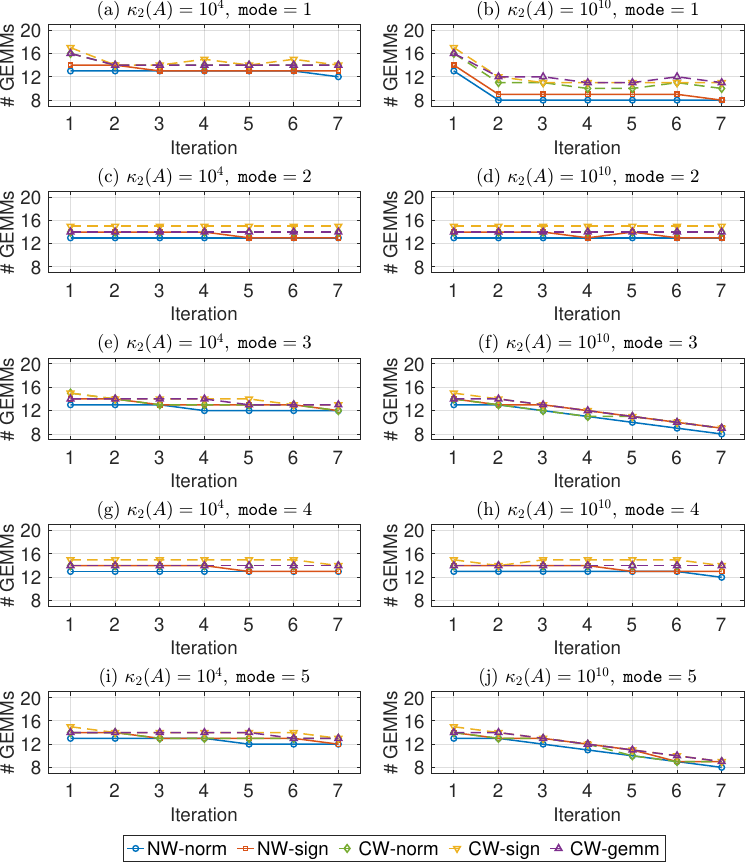}
\caption{Number of GEMMs per trailing update for two representative condition numbers, $\kappa_2(A)=10^4$ (left column) and $\kappa_2(A)=10^{10}$ (right column), with $\mathtt{mode}=1,\ldots,5$ arranged from top to bottom.
Each of the ten panels corresponds to a single matrix and displays updates $1$--$7$.
Counts include integer GEMMs and auxiliary low-precision GEMMs.}
\label{fig:gallery-experiments-iter}
\end{figure}

To examine how the number of GEMMs adapts over successive block iterations, we select two representative condition numbers, \(\kappa_2(A)=10^4\) and \(\kappa_2(A)=10^{10}\), and consider all five modes for each condition number, resulting in ten test matrices.
Figure~\ref{fig:gallery-experiments-iter} illustrates the effectiveness of incorporating historical information from the LU factorization into the accuracy constraint, as motivated by our rounding error analysis.
For both condition numbers, the number of GEMMs tends to decrease as the factorization proceeds for most of the test matrices, with a more pronounced reduction for the more ill-conditioned matrices.

For example, for \(\kappa_2(A)=10^{10}\) and modes~3 and~5, the number of GEMMs required by NW-norm decreases from 13 at the first iteration to 8 at the seventh iteration, corresponding to a reduction of nearly \(40\%\).
Similarly, for the same two matrices, CW-norm reduces the number of GEMMs from 14 to 9, corresponding to a reduction of approximately \(36\%\).
By contrast, for modes~2 and~4, the number of GEMMs remains relatively constant throughout the factorization.
These results demonstrate the potential of exploiting historical information to reduce the number of GEMMs in successive trailing updates while maintaining the desired backward stability.

\section{Conclusions}
\label{sec:conclusions}

In this work, we have developed an accuracy-driven framework for selecting the parameters of Ozaki-II matrix multiplication and applied it to block LU factorization.
By formulating a joint optimization problem in the fixed-point bit counts \(M_A\) and \(M_B\) and the number of moduli \(N\), we minimize the number of integer GEMMs subject to both accuracy and CRT constraints for a given accuracy reference and CRT strategy.
The monotonicity of these constraints allows us to reduce the optimization to a one-dimensional search.
Furthermore, under the assumptions of Lemma~\ref{lem:oz2-gemm-scalar-componentwise-gap}, we show that, for fixed \(S\) and \(\tau\), enforcing the more expensive componentwise accuracy constraints can save at most one integer GEMM compared with the scalar accuracy constraint, which motivates the use of the latter in practice.

For block LU factorization, we exploit the information available from previously computed LU factors to construct accuracy references for successive trailing updates.
This allows the accuracy requirements of individual matrix products to be adapted to those of the overall factorization.
Our rounding error analysis accounts for the errors in the construction and update of these references, and establishes normwise and componentwise backward stability for the corresponding algorithms.

Numerical experiments show that the normwise strategies consistently require fewer GEMMs than their componentwise counterparts for the same CRT strategy, whereas the componentwise strategies achieve more reliable componentwise backward accuracy.
The number of GEMMs per trailing update tends to decrease as the factorization proceeds for many of the test matrices, particularly for some ill-conditioned matrices.
Although the auxiliary low-precision GEMMs can provide tighter CRT bounds and reduce the number of integer GEMMs, the savings do not outweigh the additional GEMM calls in our experiments.
We therefore recommend the inexpensive norm-based CRT strategy (\(\tau=\mathrm{norm}\)) unless prior knowledge of the input matrices suggests substantial benefits from the auxiliary GEMMs.
In particular, NW-norm is preferable when normwise backward stability is sufficient, while CW-norm is an attractive alternative when componentwise backward stability is required.
Future work includes implementing the proposed strategies on Tensor Cores and investigating their performance in terms of execution time and data movement.
\section*{Acknowledgments}
During the preparation of this work, the authors used ChatGPT to improve language and draft MATLAB codes.
After using this tool, the authors reviewed and edited the content as needed and take full responsibility for the content of the publication.

Both authors are supported by the European Union (ERC, inEXASCALE, 101075632).
Views and opinions expressed are those of the authors only and do not necessarily reflect those of the European Union or the European Research Council.
Neither the European Union nor the granting authority can be held responsible for them. 
Both authors additionally acknowledge support from the Charles University Research Centre program No. UNCE/24/SCI/005.

\bibliographystyle{abbrvurl}
\bibliography{mybib}

\end{document}